%% file: main.tex
\documentclass[11pt,a4paper]{amsart}
\newcommand{\Title}{Interior angles and perturbations\\ of intermediate $C^*$-subalgebras}%
\newcommand{\ShortTitle}{Interior angles and perturbations}%

\newcommand{\AuthorOne}{Indrajit Ghosh}%
\newcommand{\AuthorOneAddr}{%
	Department of Mathematics, Indian Institute of Technology Kanpur, Uttar Pradesh 208 016, India
}%

\newcommand{\AuthorOneEmail}{%
	indrajitghosh912@gmail.com, indrajitg@iitk.ac.in
}%

\newcommand{\AuthorTwo}{Sumit Kumar}%
\newcommand{\AuthorTwoAddr}{Department of Mathematics, Indian Institute of Technology Kanpur, Uttar Pradesh 208016, India
}%
\newcommand{\AuthorTwoEmail}{sumitkumar.sk809@gmail.com}

\newcommand{\SubjectClassText}{Primary 46L05, 47C15, 47L40; Secondary 46L10}
\newcommand{\Dedicatory}{}
\newcommand{\Keywords}{Interior angle, intermediate $C^*$-subalgebra, Watatani index,
intermediate subfactor, Kadison--Kastler distance, kissing number,
unitary conjugacy, maximal abelian subalgebra}

\newcommand{\pdfTitle}{\Title}
\newcommand{\pdfAuthor}{Indrajit Ghosh}
\newcommand{\pdfSubject}{Mathematics, Research paper}
\newcommand{\pdfKeywords}{\Keywords}
\newcommand{\pdfCreator}{TeXlive}
\newcommand{\pdfCreationDate}{\today}
\newcommand{\pdfColorLink}{true}
\newcommand{\pdfLinkColor}{cyan}
\newcommand{\pdfUrlColor}{blue}
\newcommand{\pdfCiteColor}{magenta}
\input{preamble}

\begin{document}
	
%%%%%%%%%%%%%%%%%%%%%%%%%%%%%%%%%%%%%%%%%%%%%%%%%%%%%%%%%%%%%%%%%%%%%%
        \title[\MakeUppercase\ShortTitle]{\MakeUppercase\Title}
	\author{\AuthorOne}
	\address[Indrajit Ghosh]{\AuthorOneAddr}
	
	\email{\AuthorOneEmail}

% Author Two
    \author{\AuthorTwo}
	\address[Sumit Kumar]{\AuthorTwoAddr}
	\email{\AuthorTwoEmail}

	%    General info
	\date{}
    \dedicatory{\Dedicatory}
	\subjclass{\SubjectClassText}
	
%%%%%%%%%%%%%%%%%%%%%%%%%%%%%%%%%%%%%%%%%%%%%%%%%%%%%%%%%%%%%%%%%%%%%%
	
	\begin{abstract}
		\input{sections/abstract}
	\end{abstract}

	\maketitle%
        \thispagestyle{empty}%

\input{sections/writeup}

    \section*{Acknowledgements}
    \input{aknowledgement}

	\medskip
	%\nocite{*}
	
	\bibliographystyle{amsalpha} % Also use `amsplain`
	\bibliography{references}

\end{document}

%% file: preamble.tex
\usepackage[top=0.9in, bottom=1in, left=0.7in, right=0.7in]{geometry}
\usepackage{amsmath,amssymb,amsthm} % amssymb internally loads amsfonts
\usepackage[utf8]{inputenc}
\usepackage[T1]{fontenc}
\usepackage{mathtools}
\usepackage{mathrsfs} % renders \mathscr cmd
\usepackage{xfrac} % renders diagonal frac notation: use \sfrac{}{}
\usepackage{dsfont} % renders '1' for characteristic function...
\usepackage{array}
\usepackage{verbatim}
\usepackage{graphicx}
\usepackage{mdframed}
\usepackage{enumitem} % Give extra customization on top of itemize and enumerate
\usepackage{hyperref}
\hypersetup{
	pdftitle={\pdfTitle},
	pdfauthor={\pdfAuthor},
	pdfsubject={\pdfSubject},
	pdfcreationdate={\pdfCreationDate},
	pdfcreator={\pdfCreator},
	pdfkeywords={\pdfKeywords},
	colorlinks=\pdfColorLink,
	linkcolor={\pdfLinkColor},
	urlcolor=\pdfUrlColor,
	citecolor=\pdfCiteColor,
	pdfpagemode=UseOutlines,
}
\usepackage{tikz-cd} % Online editor: https://tikzcd.yichuanshen.de/
\usepackage{lipsum}
\usetikzlibrary{matrix,arrows}
\usepackage[english]{babel}
\usepackage{lmodern}
\usepackage{bbm} % For typing `set of natural nums`, e.g - \mathbbm{N}
\usepackage[dvipsnames]{xcolor}
\usepackage[most]{tcolorbox}
\usepackage{xparse}

\theoremstyle{plain}
\newtheorem{theorem}{Theorem}[section]
\newtheorem{proposition}[theorem]{Proposition}
\newtheorem{lemma}[theorem]{Lemma}
\newtheorem{corollary}[theorem]{Corollary}

\theoremstyle{definition}

\newtheorem{example}[theorem]{Example}

\theoremstyle{remark}
\newtheorem{remark}[theorem]{Remark}

\numberwithin{equation}{section}

\newtheoremstyle{ser}% name
{8pt}% Space above
{8pt}% Space below
{\it}% Body font
{}% Indent amount
{\sf}% Theorem head font
{:}% Punctuation after theorem head
{6mm}% Space after theorem head
{}% Theorem head spec (can be left empty, meaning `normal')

\theoremstyle{ser}

\newtheoremstyle{serr}% name
{8pt}% Space above
{8pt}% Space below
{\normalfont}% Body font
{}% Indent amount
{\sf}% Theorem head font
{.}% Punctuation after theorem head
{6mm}% Space after theorem head
{}% Theorem head spec (can be left empty, meaning `normal')

\theoremstyle{serr}

\theoremstyle{ser}

\theoremstyle{ser}

\newtheoremstyle{collabquestion}
  {8pt}
  {8pt}
  {\normalfont}
  {}
  {\sffamily\bfseries\color{blue!70!black}}
  {.}
  {.5em}
  {}

\theoremstyle{collabquestion}
\newtheorem{qninner}{Question}

\definecolor{indraRed}{rgb}{0.593, 0.183, 0.183}
\definecolor{indraPink}{rgb}{0.858, 0.188, 0.478}
\definecolor{indraBlue}{rgb}{0, 0.199, 0.398}
\definecolor{madridBlue}{rgb}{0.199, 0.199, 0.695}
\definecolor{metropolisThemeColor}{rgb}{0.105, 0.214, 0.234}
\definecolor{metropolisBarColor}{rgb}{0.984, 0.0.515, 0.015}
\definecolor{UBCblue}{rgb}{0.04706, 0.13725, 0.26667} % UBC Blue (primary)
\definecolor{UBCgrey}{rgb}{0.3686, 0.5255, 0.6235} % UBC Grey (secondary)

\makeatletter
\def\mathcolor#1#{\@mathcolor{#1}}
\def\@mathcolor#1#2#3{%
	\protect\leavevmode
	\begingroup
	\color#1{#2}#3%
	\endgroup
}
\makeatother
\makeatletter
\def\ps@headings{\ps@empty
  \def\@evenhead{\normalfont\scriptsize\hfil \leftmark{}{}\hfil}%
  \def\@oddhead{\normalfont\scriptsize\hfil \rightmark{}{}\hfil}%
  \let\@mkboth\markboth
  \def\@evenfoot{\normalfont\scriptsize\hfil\thepage\hfil}%
  \def\@oddfoot{\normalfont\scriptsize\hfil\thepage\hfil}%
}
\makeatother

\makeatletter
\def\author@andify{%
  \nxandlist {\unskip ,\penalty-1 \space\ignorespaces}%
    {\unskip {} \@@and~}%
    {\unskip \penalty-2 \space \@@and~}%
}
\makeatother
\input{macros}

%% file: macros.tex
\newcommand{\C}{\mathbb C}
\newcommand{\M}{\mathbb M}
\newcommand{\Mn}{\mathbb M_n(\C)}
\newcommand{\dkk}{\mathrm{d}_{\mathrm{KK}}}
\newcommand{\Et}{\widetilde E}
\newcommand{\norm}[1]{\lVert#1\rVert}
\DeclareMathOperator{\Ind}{Ind}
\DeclareMathOperator{\diag}{diag}
\DeclareMathOperator{\Tr}{Tr}
\DeclareMathOperator{\spn}{span}

\newcommand{\dcb}{\mathrm{d}_{\mathrm{cb}}}
\newcommand{\Un}{\mathcal U}
\newcommand{\id}{\mathrm{id}}
\newcommand{\ee}{\varepsilon}
\newcommand{\al}{\alpha(\mathcal{C},\mathcal{D})}

%% file: sections/abstract.tex
We study the rigidity of the interior angle between compatible
intermediate $C^*$-subalgebras of a unital inclusion
$\mathcal B\subsetneq\mathcal A$ of finite Watatani index.
We characterise the vanishing of the interior angle in terms
of a common central summand of the biduals and the associated
indices. In particular, if either intermediate subalgebra has
scalar centre, zero angle forces equality.

When both centres are scalar, we establish two-sided estimates
relating the interior angle to the Kadison--Kastler distance
and show that sufficiently small angles imply conjugacy by
a unitary in $\mathcal B'\cap\mathcal A$ close to the identity.
For matrix masas, we prove the sharp inequality
$\sin\alpha\leq\mathrm{d}_{\mathrm{KK}}$ and characterise equality.
We also answer a question of Gupta and Sharma affirmatively
by establishing the invariance of the interior angle under
minimal tensor products in the non-unital setting.

For irreducible inclusions, we show that the dual conditional
expectation induces a faithful tracial state on the second
relative commutant, without any simplicity assumption on the
algebras involved. Using this trace, we obtain sharp
index-dependent lower bounds for the interior angle.
The angle between distinct compatible intermediate subalgebras
properly containing $\mathcal B$ exceeds $\pi/4$, and exceeds
$\pi/3$ for incomparable pairs. Both constants are optimal.
Using purely operator-algebraic techniques, we reduce the
problem of counting compatible intermediate subalgebras to
a spherical packing problem. The resulting upper bound improves
upon the estimate $2^{D-1}$ of Azzouz, M.~Ghosh and Palcoux
for every $D\geq8$, where
$D=\dim_{\mathbb{C}}(\mathcal B'\cap\mathcal A_1)$ and $\mathcal A_1$
is the basic construction.

%% file: sections/writeup.tex
\section{Introduction}\label{sec:intro}

Let $\mathcal N\subsetneq\mathcal M$ be an irreducible inclusion
of $\mathrm{II}_1$ factors of finite Jones index
$\kappa=[\mathcal M:\mathcal N]$. Watatani
\cite[Theorem~2.2]{WatLat} proved that the lattice
$\mathcal L(\mathcal N,\mathcal M)$ of intermediate subfactors
is finite. A geometric approach to bounding its size is to
represent each intermediate subfactor above $\mathcal N$ by a point on a sphere.
How close can two such points be? We show that an angle of at
most $\pi/3$ forces one subfactor to contain the other, and an
angle of at most $\pi/4$ forces them to coincide.

The angle in question was introduced by Bakshi et al.\ \cite[Definition~2.2]{BDLR}. To each intermediate subfactor
$\mathcal P$ properly containing $\mathcal N$ they associate
the unit vector
\[
 v_{\mathcal P}=\frac{e_{\mathcal P}-e_{\mathcal N}}
                         {\norm{e_{\mathcal P}-e_{\mathcal N}}_2}
 \quad\text{in }L^2(\mathcal N'\cap\mathcal M_1).
\]
Here $\mathcal M_1$ is the basic construction, $e_{\mathcal P}$
projects onto $L^2(\mathcal P)$ and the norm comes from the
normalised trace on $\mathcal M_1$. Write
$\theta_{\mathcal N}(\mathcal P,\mathcal Q)$ for the angle
between $v_{\mathcal P}$ and $v_{\mathcal Q}$.
Bakshi et al.\ \cite[Theorems~3.6]{BDLR}
proved that this angle exceeds $\pi/3$ for distinct \emph{minimal}
intermediate subfactors. They thus bounded the number of minimal
intermediate subfactors by the kissing number $\tau_D$ in
dimension $D=\dim_{\C}(\mathcal N'\cap\mathcal M_1)$.
By applying their estimate successively on smaller intervals,
they obtained the upper bound \cite[Theorem~4.7]{BDLR}
\[
 |\mathcal L(\mathcal N,\mathcal M)|
 \leq \min\{9^\kappa,\kappa^\kappa\}.
\]

We give a direct bound for the whole lattice using the vectors
of the original inclusion. Two intermediate subalgebras
$\mathcal C$ and $\mathcal D$ are \emph{comparable} if
$\mathcal C\subseteq\mathcal D$ or $\mathcal D\subseteq\mathcal C$,
and \emph{incomparable} otherwise. A family of pairwise
incomparable intermediate subalgebras is an \emph{antichain}.
Our first step is to prove that the $\pi/3$ separation holds
on every antichain. We then use the index gap for comparable
pairs to partition all proper intermediate subfactors into
three families, each admitting a kissing configuration in
dimension $D-2$.

\subsection*{Why the base matters}
Distinct minimal intermediate subfactors intersect in
$\mathcal N$. In a general antichain the intersection can be
large and can vary from pair to pair. If one subtracts the
projection onto each intersection, the vector representing
$\mathcal P$ may depend on the choice of $\mathcal Q$. To apply
a single packing argument to the whole family, we need an
estimate with $e_{\mathcal N}$ fixed.

For example, let $G=\mathbb F_2^m$, $m\geq3$, act outerly on
$\mathcal N$ and put $\mathcal M=\mathcal N\rtimes G$. Two
distinct hyperplanes $H,J$ in $G$ give intermediate subfactors
$\mathcal P=\mathcal N\rtimes H$ and $\mathcal Q=\mathcal N\rtimes J$
with intersection $\mathcal R=\mathcal N\rtimes(H\cap J)$.
Since $|H|=|J|=\kappa/2$ and $|H\cap J|=\kappa/4$, the crossed
product formula of Bakshi and Gupta
\cite[Proposition~2.7]{BGquad} gives
\[
 \cos\theta_{\mathcal R}(\mathcal P,\mathcal Q)=0,\qquad
 \cos\theta_{\mathcal N}(\mathcal P,\mathcal Q)
 =\frac{|H\cap J|-1}{|H|-1}
 =\frac{\kappa-4}{2(\kappa-2)} .
\]
Thus the pair is orthogonal over its intersection, while its
angle over $\mathcal N$ tends to $\pi/3$ as $m$ grows. We prove
that these hyperplanes give the smallest possible angle over
the original base among all incomparable pairs at the same
ambient index.

\subsection*{Sharp bounds for the interior angle}
The argument applies to a unital inclusion
$\mathcal B\subsetneq\mathcal A$ of $C^*$-algebras equipped with
a conditional expectation $E\colon\mathcal A\to\mathcal B$ of
finite Watatani index $K=\Ind(E)$. Put $\kappa=\norm K$.
An intermediate subalgebra $\mathcal L$ is \emph{compatible}
with $E$ if there is a conditional expectation
$F_{\mathcal L}\colon\mathcal A\to\mathcal L$ satisfying
$E\circ F_{\mathcal L}=E$. Write $\mathcal A_1$ for the basic
construction, $\Et$ for the dual expectation and $e_{\mathcal L}$
for the Jones projection given by $F_{\mathcal L}$.
For compatible intermediate subalgebras $\mathcal C,\mathcal D$
properly containing $\mathcal B$, put
$p=e_{\mathcal C}-e_{\mathcal B}$ and $q=e_{\mathcal D}-e_{\mathcal B}$.
The interior angle of Bakshi and Gupta \cite[Definition~5.1]{BG}
is given by
\[
 \cos\al=\frac{\norm{\Et(pq)}}
 {\norm{\Et(p)}^{1/2}\norm{\Et(q)}^{1/2}} .
\]
In the irreducible subfactor setting above, the trace-preserving
expectation gives $\alpha=\theta_{\mathcal N}$
\cite[Remark~4.5]{GSbidual}.

Assume for the moment that $\mathcal B'\cap\mathcal A=\C1$.
For simple unital $C^*$-algebras, Bakshi and Gupta
\cite[Theorem~5.17]{BG} established the $\pi/3$ bound for
distinct minimal intermediate subalgebras. For comparable
subfactors $\mathcal N\subsetneq\mathcal Q\subsetneq\mathcal P$,
Bakshi et al.\ \cite[Fact~2.15]{BDLR} had already shown
that
\[
 \cos^2\theta_{\mathcal N}(\mathcal P,\mathcal Q)
 =\frac{[\mathcal Q:\mathcal N]-1}{[\mathcal P:\mathcal N]-1}.
\]
The index gap $[\mathcal P:\mathcal Q]\geq2$ \cite{Jones}
then gives $\theta_{\mathcal N}>\pi/4$.

Theorem~\ref{thm:irredgap} extends the comparable case to
compatible intermediate $C^*$-subalgebras and treats all
incomparable pairs without assuming simplicity. For distinct
$\mathcal C,\mathcal D$ as above and $\alpha=\al$, we prove
\[
 \sin^2\alpha\geq\frac{\kappa}{2(\kappa-1)},\qquad
 \cos\alpha\leq\frac{\kappa-4}{2(\kappa-2)}
     \quad\text{if the pair is incomparable}.
\]
Equality in the first bound holds precisely when, up to
interchange, $\mathcal C=\mathcal A$ and
$\Ind(F_{\mathcal D})=2\cdot1_{\mathcal{A}}$. For incomparable pairs,
equality in the second holds precisely when
$\Ind(F_{\mathcal C})=\Ind(F_{\mathcal D})=2\cdot1_{\mathcal{A}}$.
The strict lower bounds $\pi/4$ and $\pi/3$ are optimal even
for proper intermediate subfactors of the hyperfinite
$\mathrm{II}_1$ factor. For earlier examples of angles tending
to $\pi/3$, see Bakshi and Guin
\cite[Theorems~6.1]{BGspinlarge}.

A key ingredient in our approach is the existence of a
canonical trace on the second relative commutant.
For inclusions of simple unital $C^*$-algebras of finite
Watatani index, Bakshi and Gupta
\cite[Proposition~2.21]{BG} constructed a consistent family
of faithful tracial states on the higher relative commutants
using minimal conditional expectations. In
Proposition~\ref{prop:secondtrace}, we show that, for
irreducible inclusions, the simplicity assumption can be
dispensed with at the level of the second relative commutant.
More precisely, the dual conditional expectation determines
a faithful tracial state $\omega$ on
$\mathcal B'\cap\mathcal A_1$ through the identity
\[
 \Et(T)=\omega(T)1_{\mathcal{A}},\qquad T\in\mathcal B'\cap\mathcal A_1.
\]
To the best of our knowledge, this result has not previously
been stated explicitly in this generality in the literature
on Watatani index. We give a direct operator-algebraic proof
using quasi-bases. This trace plays a central role in both
our sharp angle estimates and the subsequent counting argument.

We briefly describe how this trace enters the proof of
Theorem~\ref{thm:irredgap}. Write
$k_{\mathcal L}=\norm{\Ind(E|_{\mathcal L})}$,
$c=k_{\mathcal C}$ and $d=k_{\mathcal D}$. Then
\[
 \cos\alpha=\frac{\lambda-1}{\sqrt{(c-1)(d-1)}},
 \qquad \lambda=\kappa\omega(e_{\mathcal C}e_{\mathcal D}).
\]
For incomparable pairs we show that $\lambda\leq\min\{c,d\}/2$.
Assume $c\geq d$. Following the product-space construction in
\cite[Lemma~3.4 and proof of Proposition~3.5]{BDLR} and
\cite[Propositions~5.15--5.16]{BG}, we obtain a projection $V$
onto $\spn(\mathcal D\mathcal C)$ with $\kappa\omega(V)=cd/\lambda$.
The order of the factors matters. The nonzero projection
$V-e_{\mathcal C}$ is right $\mathcal C$-linear, which gives
$\kappa\omega(V-e_{\mathcal C})\geq c$. Thus
$cd/\lambda\geq 2c$, independently of the intersection.
This yields the desired bound over the original base $\mathcal B$.

\subsection*{Counting compatible intermediate subalgebras}
Let $\mathcal L_E$ denote the set of compatible intermediate
subalgebras, including both endpoints, and put
$D=\dim_{\C}(\mathcal B'\cap\mathcal A_1)$. We continue to
assume irreducibility. In this generality the finiteness of
$\mathcal L_E$ is due to Gupta and Kumar
\cite[Corollary~4.3]{GK}. M.~Ghosh and Palcoux
\cite[Corollary~10.6 and Example~10.7]{GPmeet} also proved
finiteness and exhibited an irreducible inclusion of finite
index with uncountably many intermediate subalgebras when
compatibility is omitted.

For irreducible inclusions of simple unital $C^*$-algebras,
Bakshi et al.\ \cite[Theorem~3.5]{BGJmeet}
proved the upper bound $9^J$, where $J$ is the minimal index,
improving an earlier estimate of Bakshi and Gupta
\cite[Theorem~5.18]{BG}. Using the exchange equations,
Azzouz, M.~Ghosh and Palcoux
\cite[Corollary~10.4 and Theorem~10.8]{AGP} obtained
$|\mathcal L_E|\leq 2^{D-1}$ without assuming simplicity.
They ask how the estimates obtained from angles and from the
exchange equations compare for irreducible subfactors
\cite[Sections~10.6 and~12.6, Question~2]{AGP}.

Using purely operator-algebraic techniques, we reduce the counting
problem to a spherical packing problem in dimension $D-2$.
The trace in Proposition~\ref{prop:secondtrace} also yields a short
proof of the estimate $D\leq\kappa$ from
\cite[proof of Corollary~10.4]{AGP}.
Write $\tau_j$ for the kissing
number in dimension $j$ and set $\tau_0=0$. For every antichain
$\mathcal F$ of proper compatible intermediate subalgebras,
Proposition~\ref{prop:threecodes} gives
\[
 |\mathcal F|\leq\left\lfloor\frac{\tau_{D-2}}{2}\right\rfloor,
 \qquad
 |\mathcal L_E|\leq
 2+3\left\lfloor\frac{\tau_{D-2}}{2}\right\rfloor .
\]
Here \emph{proper} excludes both endpoints. The two estimates
come from the same construction. From each Jones projection
we remove its components along $e_{\mathcal B}$ and
$1-e_{\mathcal B}$, then normalise the resulting vector. On an antichain the resulting
vectors have pairwise inner products in $[-1/2,1/2)$.
We can therefore adjoin all their negatives and obtain twice
as many points in a kissing configuration in dimension at most
$D-2$.

Comparable pairs require a further step. We group the proper
intermediate subalgebras according to
$\lfloor\log_2 k_{\mathcal C}\rfloor$ modulo three. Within any
one group, distinct comparable members have indices over
$\mathcal B$ in ratio greater than four. The comparable-pair
formula then gives the separation needed for the same geometric
argument. Each of the three groups therefore contributes at most
$\lfloor\tau_{D-2}/2\rfloor$ members. Adding the two endpoints
gives the bound for $\mathcal L_E$.

For every $D\geq8$, our bound for $|\mathcal L_E|$ is strictly
smaller than the bound $2^{D-1}$ of Azzouz, M.~Ghosh and Palcoux.\footnote{Put $j=D-2$. For $6\leq j\leq12$
this follows from \cite[Table~1]{MV}. For $j\geq13$,
an open spherical cap of radius $\pi/4$ contains at most $j$ points
of a kissing configuration. Their projections onto the hyperplane
orthogonal to the pole have strictly negative pairwise inner products
and hence are affinely independent. Averaging over the pole gives
$\tau_j\leq j\int_0^\pi\sin^{j-2}u\,du/
\int_0^{\pi/4}\sin^{j-2}u\,du\leq j(j-1)2^{(j-1)/2}=:U_j$,
since the numerator integral is at most $5\pi/16<1$ and inserting
$\cos u$ decreases the denominator. Now $2+3U_{13}/2<2^{14}$
and $U_{j+1}/U_j=\sqrt2(j+1)/(j-1)<2$ for $j\geq13$.}
To our knowledge, this improves on all previous general bounds
expressed in terms of $D$ alone. For instance, at $D=8$ the estimate $\tau_6\leq76$
\cite[Theorem~1.1]{Tomar} gives $116$ in place of $128$.

For $D=3,4,5,6$, the values $\tau_1=2$, $\tau_2=6$, $\tau_3=12$
and $\tau_4=24$ give the bounds $5$, $11$, $20$ and $38$,
respectively, each larger than $2^{D-1}$. The case $D=7$ depends
on $\tau_5$. Tomar's bound $\tau_5\leq43$
\cite[Theorem~1.1]{Tomar} gives $65$, one more than the exchange bound $64$.
The expression $2+3\lfloor\tau_5/2\rfloor$ is strictly smaller
than $64$ if and only if $\tau_5\leq41$.

\subsection*{When does zero angle imply equality?}
Without irreducibility, even the conclusion at angle zero
depends on which angle we consider. For the tracial angle,
$\theta_{\mathcal N}(\mathcal P,\mathcal Q)=0$ implies
$v_{\mathcal P}=v_{\mathcal Q}$. Hence
$e_{\mathcal P}-e_{\mathcal N}$ and $e_{\mathcal Q}-e_{\mathcal N}$
are proportional nonzero projections and therefore equal
\cite[Proposition~2.3]{BDLR}. For the interior angle, vanishing means equality in the
Cauchy--Schwarz inequality for the norm of an algebra-valued
inner product. Such equality need not imply proportionality. Bakshi and Gupta
\cite[Proposition~5.10(1)]{BG} proved that zero angle forces
equality for irreducible quadruples of simple unital
$C^*$-algebras. Gupta and Sharma \cite[Remark~3.4]{GS}
pointed out the difficulty of the general implication and
proved it for maximal abelian self-adjoint subalgebras (masas)
in $\M_2(\C)$ and for certain crossed
products \cite[Corollaries~4.5(2) and~5.3(2)]{GS}.

Even the presence of a common direct summand does not decide
the question. Let $\Delta_n$ be the diagonal algebra in $\Mn$
and let $H$ be the rotation through $\pi/4$ on $\C^2$. In
$\M_{m+2}(\C)$ with the normalised trace onto the scalars, put
\[
 \mathcal C_m=\Delta_2\oplus\C I_m,\qquad
 \mathcal D_m=H\Delta_2H^*\oplus\C I_m .
\]
For $m=1$ the angle is zero, although the algebras are distinct.
For $m=2$ its cosine is $1/3$ (Example~\ref{ex:weights}).
Only the multiplicity of the common summand has changed.
Doubling it lowers the restricted index on that summand
relative to the index on the other two atoms.

Theorem~\ref{thm:summand} characterises vanishing for arbitrary
finite Watatani index. Put
\[
 K_{\mathcal L}=\Ind(E|_{\mathcal L}),\qquad
 X_{\mathcal L}=K^{-1}(K_{\mathcal L}-1)
               =\Et(e_{\mathcal L}-e_{\mathcal B}).
\]
We prove that $\al=0$ if and only if there is a nonzero
projection $s\in Z(\mathcal C^{**})\cap Z(\mathcal D^{**})$
such that, inside $\mathcal A^{**}$,
\[
 s\mathcal C^{**}=s\mathcal D^{**},\qquad
 \norm{X_{\mathcal C}s}=\norm{X_{\mathcal C}},\qquad
 \norm{X_{\mathcal D}s}=\norm{X_{\mathcal D}} .
\]
For $K=\kappa1$ one can equivalently require a common summand
on which $K_{\mathcal L}s=k_{\mathcal L}s$ for
$\mathcal L=\mathcal C,\mathcal D$. At zero angle we first obtain a
spectral projection on which the two Jones projections agree.
The conditional expectations turn this agreement into a common
right ideal. The weak$^*$-closed two-sided ideal it generates
provides the central projection $s$. If
$\mathcal B'\cap\mathcal A$ is finite dimensional, one can
take $s$ in the original algebras. Example~\ref{ex:fields}
shows why the biduals are necessary in general.
For arbitrary $K$, a scalar centre for \emph{either} intermediate
subalgebra suffices to conclude that zero angle forces equality
(Corollary~\ref{cor:simple}).

In particular, both angles detect equality of intermediate
subfactors, even for reducible inclusions. Bakshi and Gupta \cite[Remark~5.2(4)]{BG} distinguished
the two definitions and noted that the minimal expectation
can differ from the trace-preserving one. We compare the
angles using the \emph{same} trace-preserving expectation.
Corollary~\ref{cor:trace} gives
\[
 \alpha\leq\theta_{\mathcal N},\qquad
 \alpha=\theta_{\mathcal N}
 \ \Longleftrightarrow\
 \Et\big((e_{\mathcal P}-e_{\mathcal N})
         (e_{\mathcal Q}-e_{\mathcal N})\big)\in\C1 .
\]
Example~\ref{ex:index} gives $\cos\alpha=5/9$ and
$\cos\theta_{\mathcal N}=11/27$.

\subsection*{Small angles and perturbations}
The Kadison--Kastler distance ($\dkk$) \cite{KK} is the Hausdorff
distance between the closed unit balls. In the example
with $m=1$, $\mathcal D_1$ contains $E_{12}+E_{21}$, whose
distance from $\mathcal C_1$ is one. Thus the angle vanishes
while the distance is maximal. When both intermediate subalgebras have scalar
centre we obtain a quantitative version of the equality
criterion. Writing $\dcb$ for the supremum of the Kadison--Kastler
distances over all matrix amplifications, Theorem~\ref{th:main}
gives
\[
 \frac{\sin\alpha}{\sqrt{2\kappa}}\leq
 \dkk(\mathcal C,\mathcal D)\leq\dcb(\mathcal C,\mathcal D)
 \leq2\kappa\sin\alpha .
\]
Perturbation results of Ino and Watatani \cite{IW} and Dickson
\cite[Theorem~3.7]{Dickson} give unitary conjugacy from metric
closeness. Here the difficulty is to pass from control on one
spectral subspace to control of the entire unit ball. Averaging
over a quasi-basis achieves this at every matrix level. If
$\sin\alpha<1/(22\kappa)$, we obtain a unitary
$v\in\mathcal B'\cap\mathcal A$ such that $v\mathcal C v^*=\mathcal D$
and $\norm{v-1}\leq40\kappa\sin\alpha$
(Corollary~\ref{cor:conj}). In an irreducible inclusion $v$
must be scalar. This already gives a separation estimate for
distinct compatible intermediate subalgebras. This estimate
deteriorates as $\kappa$ grows.

Gupta and Sharma
\cite[Proposition~5.5 and p.~20]{GSbidual} proved invariance
under tensoring all four algebras with a common unital algebra
and asked about the non-unital case. Theorem~\ref{th:nonunital}
proves invariance for every nonzero $C^*$-algebra, using the
minimal tensor product. Taking tensor powers of the pair itself
has a different effect. At scalar index, zero angle persists
and every positive angle tends to $\pi/2$
(Proposition~\ref{prop:tensor}). For distinct matrix masas
the distance of the tensor powers eventually equals one
in either case (Corollary~\ref{cor:tensor}).

\subsection*{Matrix masas}
In our study of matrix masas \cite[Theorem~6.15]{GKmasas},
we proved that $\dkk(\mathcal C,\mathcal D)=\sin\al$ for
any two masas in $\M_2(\C)$.
This identity fails in general for $n\geq3$
\cite[Remark~6.25]{GKmasas}. Does a small distance still force
a small angle, and conversely?

Let $\mathcal C=u\Delta_nu^*$ and $\mathcal D=v\Delta_nv^*$
be masas in $\Mn$, and put $w=u^*v$. For the normalised
trace onto the scalars, the angle formula of
\cite[Theorem~6.18]{GKmasas} reads
\[
 \cos\al=\frac{\norm{T_w}}{n-1},\qquad
 T_w=\big[(n|w_{ij}|^2-1)w_{ij}\big]_{i,j=1}^n
 \quad(n\geq2).
\]
In Proposition~\ref{prop:angle} we give a short proof using
the minimal projections of the two masas. For $n=2$ we recover
the corrected formula of
\cite[Proposition~3.19]{GKmasas}. In Gupta and Sharma's formula
\cite[Theorem~4.4]{GS}, the exponent of $2|w_{11}||w_{12}|$
under the square root should be $2$ in place of $4$.

In \cite[Remark~6.19]{GKmasas} we exhibited distinct masas at
zero angle for every $n\geq3$. Here we characterise all such
pairs. Since both restricted indices are $nI_n$,
Theorem~\ref{thm:summand} reduces vanishing of the angle to
agreement on a nonzero direct summand. For masas this is
equivalent to sharing a rank-one projection. The multiplicity
of $n-1$ as a singular value of $T_w$ counts these common
projections (Corollary~\ref{cor:common-atoms}).

We prove in Theorem~\ref{thm:compare} that
$\sin\al\leq\dkk(\mathcal C,\mathcal D)$ in every dimension.
For $n\geq3$, equality holds precisely when the masas coincide
or $w$ is a Hadamard unitary. In each such dimension, the
coordinate rotations of \cite[Theorem~5.3]{GKmasas} fix a
common atom and realise every distance in $[0,1]$ at angle zero.
Even with scalar intersection, the angle can be arbitrarily
small at any prescribed distance in $(0,1]$
(Theorem~\ref{thm:ranges}).

In dimension two the Pimsner--Popa constant $\lambda$ is $1/2$
for every distinct pair of masas \cite[Proposition~4.10]{GKmasas},
although their distance ranges over $(0,1]$. In any dimension,
if $0<d=\dkk(\mathcal C,\mathcal D)<1$, each row of $(|w_{ij}|^2)$
has an entry at least $(1+\sqrt{1-d^2})/2$
(Lemma~\ref{lem:column}). This yields a strict improvement of
the bound $h\leq-\log\lambda$ of Bakshi and Guin
\cite[Proposition~2.18]{BGu} for Choda's modified relative
entropy \cite{Choda}. Theorem~\ref{thm:entropy} also
characterises equality in the refined bound.

\section{The interior angle and the basic construction}\label{sec:prelim}

We recall Watatani's basic construction \cite{Wat} and fix the
conventions of \cite[Sections~2 and~3]{GS}.
Inclusions are unital except where explicitly stated.
Let $E\colon \mathcal{A}\to \mathcal{B}$ be a conditional expectation.
A finite family
$\{\lambda_i\}_{i=1}^m\subset \mathcal{A}$ is a \emph{quasi-basis} if
\begin{equation}\label{eq:qb}
  x=\sum_i\lambda_i E(\lambda_i^*x)
   =\sum_i E(x\lambda_i)\lambda_i^* \qquad(x\in \mathcal{A}).
\end{equation}
We assume that $E$ has finite Watatani index, that is, such a
family exists. Then $E$ is faithful, and
\[
        K=\Ind(E)=\sum_i\lambda_i\lambda_i^*\in Z(\mathcal{A}),
               \qquad \kappa=\norm K .
\]
The element $K$ is positive, invertible and independent of the
quasi-basis. We say that the index is scalar if $K=\kappa1_{\mathcal{A}}$.

Equip $\mathcal{A}$ with the right Hilbert $\mathcal{B}$-module structure given by
$\langle x,y\rangle_{\mathcal{B}}=E(x^*y)$ and put
$\norm x_E=\norm{E(x^*x)}^{1/2}$. For any expectation $G$
with quasi-basis $(v_i)$ and $\Ind(G)\leq k1_{\mathcal{A}}$, the row
$V=(v_i)_i$ and the column $U=(G(v_i^*x))_i$ satisfy
$x=VU$ and $U^*U=G(x^*x)$. This proves the Pimsner--Popa inequality
\begin{equation}\label{eq:pp}
                 x^*x\leq kG(x^*x)
\end{equation}
and, in particular, equivalence of the two norms on $\mathcal{A}$.

Identify $\mathcal{A}$ with its action by left multiplication. The Jones
projection $e_{\mathcal{B}}$ acts by $e_{\mathcal{B}}(x)=E(x)$. In the reduced basic
construction $\mathcal{A}_1=C^*(\mathcal{A},e_{\mathcal{B}})$,
\[
       e_{\mathcal{B}}xe_{\mathcal{B}}=E(x)e_{\mathcal{B}},\qquad \sum_i\lambda_i e_{\mathcal{B}}\lambda_i^*=1_{\mathcal{A}} .
\]
The dual expectation $\Et\colon \mathcal{A}_1\to \mathcal{A}$ has quasi-basis
$(\lambda_i e_{\mathcal{B}} K^{1/2})_i$ and satisfies
\begin{equation}\label{eq:dual}
  \Et(xe_{\mathcal{B}}y)=K^{-1}xy,\qquad
  \Ind(\Et)=\sum_i\lambda_i e_{\mathcal{B}} K e_{\mathcal{B}}\lambda_i^*\leq\kappa1_{\mathcal{A}} .
\end{equation}
See \cite[Remark~2.3(3)]{GS} and
\cite[Propositions~2.3.2 and~2.3.4]{Wat}.
In particular \eqref{eq:pp} applies to both $E$ and $\Et$ with
the same constant $\kappa$.

For a compatible intermediate subalgebra $\mathcal{L}$, the expectation
$F_{\mathcal{L}}$ is unique \cite[Remark~2.4]{GS}. The map $x\mapsto F_{\mathcal{L}}(x)$
is the orthogonal projection $e_{\mathcal{L}}$ onto $\mathcal{L}$ on the Hilbert
$\mathcal{B}$-module, since $E(y^*x)=E(y^*F_{\mathcal{L}}(x))$ for $y\in \mathcal{L}$.
In particular $e_{\mathcal{L}}$ commutes with $\mathcal{L}$ and $e_{\mathcal{L}}e_{\mathcal{B}}=e_{\mathcal{B}}=e_{\mathcal{B}}e_{\mathcal{L}}$.

Applying $F_{\mathcal{L}}$ to \eqref{eq:qb} for $x\in \mathcal{L}$ shows that
$(F_{\mathcal{L}}(\lambda_i))_i$ is a quasi-basis for $E|_{\mathcal{L}}$. Write
$K_{\mathcal{L}}=\Ind(E|_{\mathcal{L}})\in Z(\mathcal{L})$ and $k_{\mathcal{L}}=\norm{K_{\mathcal{L}}}$. For any
quasi-basis $(c_i)_i$ of this restriction,
\begin{equation}\label{eq:inter}
            e_{\mathcal{L}}=\sum_i c_i e_{\mathcal{B}}c_i^*,\qquad \Et(e_{\mathcal{L}})=K^{-1}K_{\mathcal{L}} .
\end{equation}
Indeed, apply the sum to $x\in \mathcal{A}$ and use
$E(c_i^*x)=E(c_i^*F_{\mathcal{L}}(x))$, then use \eqref{eq:dual}.
See also the identities in \cite[Proposition~2.7(4)--(6)]{GS}.
As $e_{\mathcal{B}}\leq e_{\mathcal{L}}\leq1$,
we have $1\leq K_{\mathcal{L}}\leq K$.

We shall also need an index bound for $F_{\mathcal{L}}$ itself.
The second expansion in \eqref{eq:qb} for $E|_{\mathcal{L}}$ gives
\[
 \sum_i\lambda_i F_{\mathcal{L}}(\lambda_i^*x)
   =\sum_{i,j}\lambda_i E(\lambda_i^*x c_j)c_j^*
   =xK_{\mathcal{L}}\qquad(x\in\mathcal{A}).
\]
Here we used compatibility in the first equality. Since
$K_{\mathcal{L}}$ is central in $\mathcal{L}$, it follows by
bimodularity and by taking adjoints that
$(\lambda_iK_{\mathcal{L}}^{-1/2})_i$ is a quasi-basis for
$F_{\mathcal{L}}$. Consequently
\begin{equation}\label{eq:interPP}
 \Ind(F_{\mathcal{L}})=\sum_i\lambda_i K_{\mathcal{L}}^{-1}\lambda_i^*
 \leq K,\qquad
 F_{\mathcal{L}}(x)\geq\kappa^{-1}x\quad(x\in\mathcal{A}_+).
\end{equation}
The last inequality follows from \eqref{eq:pp}.

Let $\mathcal{C},\mathcal{D}$ be compatible intermediate subalgebras properly containing
$\mathcal{B}$. We use the notation
\[
 p=e_{\mathcal{C}}-e_{\mathcal{B}},\quad q=e_{\mathcal{D}}-e_{\mathcal{B}},\qquad
 X=\Et(p),\quad Y=\Et(q),\quad z=\Et(pq).
\]
Put $a=\norm X$ and $b=\norm Y$. In the notation of the introduction
$X=X_{\mathcal{C}}$ and $Y=X_{\mathcal{D}}$.
The projections $p,q$ are nonzero, so $1/\kappa\leq a,b\leq1$
by \eqref{eq:pp} and \eqref{eq:dual}. By bimodularity,
\begin{equation}\label{eq:XY}
 X=K^{-1}(K_{\mathcal{C}}-1_{\mathcal{A}})\in \mathcal{C}'\cap \mathcal{A},\qquad
 Y=K^{-1}(K_{\mathcal{D}}-1_{\mathcal{A}})\in \mathcal{D}'\cap \mathcal{A},\qquad z\in \mathcal{B}'\cap \mathcal{A} .
\end{equation}
When $K=\kappa1_{\mathcal{A}}$, we have $X\in Z(\mathcal{C})$ and $Y\in Z(\mathcal{D})$.
For general $K$ these last two containments may fail, as
Example~\ref{ex:nonscalar} shows. In particular, the formula for
$\Et(e_{\mathcal{L}})$ in \cite[Proposition~2.7(6)]{GS} gives
membership in $\mathcal{L}'\cap\mathcal{A}$ in general. In fact,
$\Et(e_{\mathcal{L}})\in Z(\mathcal{L})$ if and only if
$K\in\mathcal{L}$, since $K_{\mathcal{L}}$ is invertible in
$Z(\mathcal{L})$ and $K$ is central in $\mathcal{A}$.

The dual expectation gives the $\mathcal{A}$-valued inner product
$\langle u,v\rangle_{\mathcal{A}}=\Et(u^*v)$ on $\mathcal{A}_1$.
The interior angle $\alpha(\mathcal{C},\mathcal{D})\in[0,\pi/2]$ is defined by
\begin{equation}\label{eq:cos}
 \cos\alpha(\mathcal{C},\mathcal{D})=
 \frac{\norm{\Et(p^*q)}}{\norm{\Et(p^*p)}^{1/2}
                           \norm{\Et(q^*q)}^{1/2}}
 =\frac{\norm z}{\sqrt{ab}} .
\end{equation}
See \cite[Definition~5.1]{BG} and \cite[Definition~3.1]{GS}.
The last equality uses $p^*p=p$, $q^*q=q$ and $p^*q=pq$.
Although both projections have operator norm one, their norms
in this Hilbert $\mathcal{A}$-module are $\sqrt a$ and $\sqrt b$.

For quasi-bases $(c_i)$ and $(d_j)$ of $E|_{\mathcal{C}}$ and $E|_{\mathcal{D}}$,
respectively, \eqref{eq:inter} and $pq=e_{\mathcal{C}}e_{\mathcal{D}}-e_{\mathcal{B}}$ give
\begin{equation}\label{eq:mix}
             Kz=\sum_{i,j}c_iE(c_i^*d_j)d_j^*-1 .
\end{equation}
In the scalar-index case, \cite[Proposition~3.3(1)]{GS} yields
\begin{equation}\label{eq:qbang}
   \cos\alpha(\mathcal{C},\mathcal{D})=
   \frac{\big\|\sum_{i,j}c_i E(c_i^*d_j)d_j^*-1\big\|}
        {\norm{K_{\mathcal{C}}-1}^{1/2}\norm{K_{\mathcal{D}}-1}^{1/2}} .
\end{equation}

\subsection*{Averaging and relative commutants}
The following elementary observation will be used to pass from a
single projection to a central summand. We may arrange that $(c_i)$
contains $1_{\mathcal{A}}$ by adjoining $1_{\mathcal{A}}$ to the family $(c_i-E(c_i))_i$.
This follows by applying the original expansion to $x-E(x)$.
For $f\in \mathcal{B}'\cap \mathcal{C}$ put
\begin{equation}\label{eq:central}
                     T_f=\sum_i c_i f c_i^*\in Z(\mathcal{C}).
\end{equation}
To see centrality, expand $xc_i$ in the quasi-basis and move the
coefficients past $f$. For $x\in \mathcal{C}$ this gives
\[
 xT_f=\sum_{i,j}c_j f E(c_j^*xc_i)c_i^*
     =\sum_j c_j f c_j^*x=T_fx .
\]
If $f\geq0$, the term for $1_{\mathcal{A}}$ gives $T_f\geq f$.
The same identities hold in the biduals by normal extension.

For clarity, we give the part of Watatani's finite-dimensionality
result needed below (see \cite[Proposition~2.7.3]{Wat} and
\cite[proof of Theorem~4.2]{GK}).
\begin{equation}\label{eq:finiteness}
 \dim Z(\mathcal{C})<\infty\ \Longrightarrow\
 \dim Z(\mathcal{B})<\infty\ \Longrightarrow\
 \dim(\mathcal{B}'\cap\mathcal{A})<\infty .
\end{equation}
For pairwise orthogonal norm-one positive elements $f_j$ of
$Z(\mathcal{B})$ we have $\sum_j f_j\leq1_{\mathcal{A}}$. Thus
$\norm{T_{f_j}}\geq1$ and $\sum_j T_{f_j}\leq K_{\mathcal{C}}$.
Summing the coordinates in the finite-dimensional commutative
algebra $Z(\mathcal{C})$ bounds the size of the family by
$k_{\mathcal{C}}\dim Z(\mathcal{C})$. For such a family in
$\mathcal{B}'\cap\mathcal{A}$, the elements $E(f_j)$ belong to
$Z(\mathcal{B})$, have norm at least $1/\kappa$ by \eqref{eq:pp},
and sum to at most $1$. The corresponding bound is
$\kappa\dim Z(\mathcal{B})$.

These bounds imply \eqref{eq:finiteness} since an infinite-dimensional
unital $C^*$-algebra admits arbitrarily large such families.
Indeed, in a family of largest possible size each member must be
a projection, since two distinct positive spectral values would
allow it to be split by continuous functional calculus. These
projections sum to $1$ and are minimal, by the same maximality
argument in each corner. The space between any two minimal
projections has dimension at most one, so the algebra is finite
dimensional.

\section{Vanishing of the interior angle}\label{sec:zero}

The top of the spectrum of $z^*z$ need not be isolated, so we take
spectral projections in $\mathcal{A}^{**}$. We identify each algebra with its
canonical image in its bidual and use the normal inclusions
$\mathcal{C}^{**},\mathcal{D}^{**}\subseteq \mathcal{A}^{**}\subseteq \mathcal{A}_1^{**}$. Thus $p,q,X,Y,z$
retain their notation under these embeddings. We distinguish the
expectations from their normal extensions. For the passage to biduals
in the study of interior angles, see \cite[Proposition~5.2]{GSbidual}. 

\begin{lemma}\label{lem:bidual}
For $\mathcal{L}=\mathcal{C},\mathcal{D}$, the maps
\[
   \widehat F_{\mathcal{L}}:=F_{\mathcal{L}}^{**}\colon \mathcal{A}^{**}\to \mathcal{L}^{**},\quad
   \widehat E:=E^{**}\colon \mathcal{A}^{**}\to \mathcal{B}^{**},\quad
   \Phi:=(\Et)^{**}\colon \mathcal{A}_1^{**}\to \mathcal{A}^{**}
\]
are faithful normal conditional expectations.
For $x\in \mathcal{A}^{**}$ the following conditions are equivalent.
\begin{enumerate}
\item[\rm (i)] $px=qx$ in $\mathcal{A}_1^{**}$.
\item[\rm (ii)] $\widehat F_{\mathcal{C}}(xh)=\widehat F_{\mathcal{D}}(xh)$ for every $h\in \mathcal{A}^{**}$.
\end{enumerate}
If $I$ is a common two-sided ideal of $\mathcal{C}^{**}$ and $\mathcal{D}^{**}$, then \textup{(i)} holds
for every $x\in I$.
\end{lemma}
\begin{proof}
The bidual maps are normal conditional expectations. Bimodularity
passes to the biduals by separate weak$^*$ continuity of
multiplication. The inequalities \eqref{eq:pp}, \eqref{eq:dual}
and \eqref{eq:interPP} pass to the normal extensions since the
second adjoint of a positive map is positive. Thus all three
expectations are faithful. The finite quasi-basis identities also
extend by normality.

For $y\in \mathcal{A}$ one has $e_{\mathcal{L}}ye_{\mathcal{B}}=F_{\mathcal{L}}(y)e_{\mathcal{B}}$ by applying both sides to module vectors. By
normality this becomes
\[
                e_{\mathcal{L}}ye_{\mathcal{B}}=\widehat F_{\mathcal{L}}(y)e_{\mathcal{B}}\qquad(y\in \mathcal{A}^{**}).
\]
The map $y\mapsto ye_{\mathcal{B}}$ is injective on $\mathcal{A}^{**}$, since
$\Phi(ye_{\mathcal{B}}y^*)=K^{-1}yy^*$. Suppose that \textup{(i)} holds.
Then $(e_{\mathcal{C}}-e_{\mathcal{D}})x=(p-q)x=0$. For every $h\in \mathcal{A}^{**}$ we obtain
\[
  0=(e_{\mathcal{C}}-e_{\mathcal{D}})xhe_{\mathcal{B}}
   =\big(\widehat F_{\mathcal{C}}(xh)-\widehat F_{\mathcal{D}}(xh)\big)e_{\mathcal{B}} .
\]
Injectivity gives \textup{(ii)}. Conversely, assuming \textup{(ii)}
and taking $h=\lambda_i$ for each $i$, we obtain
\[
 (p-q)x
 =\sum_i\big(\widehat F_{\mathcal{C}}(x\lambda_i)-\widehat F_{\mathcal{D}}(x\lambda_i)\big)
                  e_{\mathcal{B}}\lambda_i^*=0 ,
\]
where we used $\sum_i\lambda_i e_{\mathcal{B}}\lambda_i^*=1$.

Finally, if $x\in I$ and $h\in \mathcal{A}^{**}$, then both $\widehat F_{\mathcal{C}}(xh)=x\widehat F_{\mathcal{C}}(h)$
and $\widehat F_{\mathcal{D}}(xh)=x\widehat F_{\mathcal{D}}(h)$ belong to $I$. For $y\in I$,
\[
    \widehat E(y^*\widehat F_{\mathcal{C}}(xh))
       =\widehat E(y^*xh)=\widehat E(y^*\widehat F_{\mathcal{D}}(xh)).
\]
Taking $y=\widehat F_{\mathcal{C}}(xh)-\widehat F_{\mathcal{D}}(xh)$ gives
$\widehat E(y^*y)=0$. Faithfulness gives $y=0$, proving \textup{(ii)}
and hence \textup{(i)}.
\end{proof}

\Needspace{16\baselineskip}
\begin{theorem}\label{thm:summand}
Let $E\colon \mathcal{A}\to \mathcal{B}$ have finite Watatani index $K$ and let $\mathcal{C},\mathcal{D}$
be compatible intermediate subalgebras properly containing $\mathcal{B}$.
Then $\alpha(\mathcal{C},\mathcal{D})=0$ if and only if there is a nonzero projection
$s\in Z(\mathcal{C}^{**})\cap Z(\mathcal{D}^{**})$ satisfying
\begin{equation}\label{eq:nonscalar}
      s\mathcal{C}^{**}=s\mathcal{D}^{**},\qquad \norm{Xs}=a,\qquad \norm{Ys}=b .
\end{equation}
In this case $a=b$.

If $K=\kappa1_{\mathcal{A}}$, the equivalent condition can be written as
the existence of a nonzero projection $s\in Z(\mathcal{C}^{**})\cap Z(\mathcal{D}^{**})$ with
\begin{equation}\label{eq:summand}
      s\mathcal{C}^{**}=s\mathcal{D}^{**},\qquad K_{\mathcal{C}}s=k_{\mathcal{C}}s,\qquad K_{\mathcal{D}}s=k_{\mathcal{D}}s .
\end{equation}
At scalar index and zero angle $k_{\mathcal{C}}=k_{\mathcal{D}}$, and the largest
projection in \eqref{eq:summand} is
\begin{equation}\label{eq:r}
                   r=\mathbf1_{\{ab\}}(z^*z)\quad\text{in } \mathcal{A}^{**}.
\end{equation}
If $\mathcal{B}'\cap\mathcal{A}$ is finite dimensional, one may
replace $\mathcal{C}^{**},\mathcal{D}^{**}$ by $\mathcal{C},\mathcal{D}$
in each criterion under its stated index hypothesis.
\end{theorem}

\begin{proof}
The projection $r$ in \eqref{eq:r} initially belongs only to
$\mathcal{A}^{**}$. At zero angle the Jones projections agree on
its range. We use the two expectations to turn this agreement
into a common right ideal and then construct a two-sided ideal
with central unit $s\geq r$. The distinction between $r$ and $s$
is necessary for nonscalar $K$.

\smallskip
Assume $\alpha(\mathcal{C},\mathcal{D})=0$. By \eqref{eq:cos},
$\norm{z^*z}=\norm z^2=ab$. Choose a state $\varphi$ on $\mathcal{A}$
attaining this norm. If $\mu$ is the spectral measure of $z^*z$
associated with the normal extension $\widehat\varphi$ to $\mathcal{A}^{**}$,
then
\[
  \int_{[0,ab]}(ab-\lambda)\,d\mu(\lambda)
       =ab-\widehat\varphi(z^*z)=0 .
\]
The integrand is strictly positive on $[0,ab)$, so
$\widehat\varphi(r)=\mu(\{ab\})=1$. In particular, $r\ne0$.
By \eqref{eq:XY}, $r$ commutes with $\mathcal{B}^{**}$.

Set $w=a^{-1}zr$. Since $z^*zr=ab\,r$, we have $w^*w=(b/a)r$
and $rz^*w=w^*zr=br$. By $\mathcal{A}^{**}$-bimodularity,
\begin{align*}
  0\leq\Phi\big((qr-pw)^*(qr-pw)\big)
    &=rYr-rz^*w-w^*zr+w^*Xw\\
    &=-r(b1-Y)r-w^*(a1-X)w\leq0 .
\end{align*}
Both positive terms vanish. Taking square roots yields
$(b1-Y)^{1/2}r=0$ and $(a1-X)^{1/2}w=0$, so $Yr=br$ and $Xw=aw$.
Faithfulness of $\Phi$ gives $qr=pw$. Applying $\Phi$ yields
$br=Yr=Xw=aw$. Thus $w=(b/a)r$, and comparison of
$(b/a)^2r=w^*w=(b/a)r$ gives $a=b$ and $w=r$. We have proved
\begin{equation}\label{eq:pr}
              pr=qr,\qquad Xr=Yr=zr=ar .
\end{equation}

\smallskip
By Lemma~\ref{lem:bidual},
$\widehat F_{\mathcal{C}}(rh)=\widehat F_{\mathcal{D}}(rh)$ for every $h\in \mathcal{A}^{**}$. Hence
\[
             J=\widehat F_{\mathcal{C}}(r\mathcal{A}^{**})=\widehat F_{\mathcal{D}}(r\mathcal{A}^{**})
                    \subseteq \mathcal{C}^{**}\cap \mathcal{D}^{**}
\]
is a right ideal of both algebras. Indeed,
$\widehat F_{\mathcal{L}}(rh)c=\widehat F_{\mathcal{L}}(rhc)$ for $c\in \mathcal{L}^{**}$, $\mathcal{L}=\mathcal{C},\mathcal{D}$.
The element $t=\widehat F_{\mathcal{C}}(r)=\widehat F_{\mathcal{D}}(r)$ lies in $J$,
is positive and nonzero by faithfulness, and commutes with $\mathcal{B}^{**}$.
Put
\[
           I=\overline{\spn}^{\,w^*}\{u^*v:u,v\in J\}.
\]
Since $c(u^*v)=(uc^*)^*v$ and $(u^*v)c=u^*(vc)$ for $c$ in
either algebra, $I$ is a weak$^*$-closed two-sided ideal in both.
From $t^2\in I$ we obtain $t\in I$ by functional calculus.

Take a quasi-basis $(c_i)$ for $E|_{\mathcal{C}}$ containing $1$ and form
$T_t$ as in \eqref{eq:central}. The terms $c_itc_i^*$ belong to
$I$, so $T_t\in I\cap Z(\mathcal{C}^{**})$ and $T_t\geq t$. Its support projection
$s=\mathbf1_{(0,\infty)}(T_t)$ lies in $I\cap Z(\mathcal{C}^{**})$ by
weak$^*$ closure. Since $(1-s)t(1-s)=0$,
\[
            \widehat F_{\mathcal{C}}((1-s)r(1-s))=(1-s)t(1-s)=0 .
\]
Faithfulness implies $r\leq s$. Thus $s\widehat F_{\mathcal{C}}(rh)=
\widehat F_{\mathcal{C}}(srh)=\widehat F_{\mathcal{C}}(rh)$, so $sJ=J$.
For $u,v\in J$, centrality in $\mathcal{C}^{**}$ gives
$su^*v=u^*sv=u^*v$. By weak$^*$ continuity $s$ is the identity
of $I$. As $s\in I$ and $I$ is an ideal of both algebras, we have
\[
 s\mathcal{C}^{**}\subseteq I=sI\subseteq s\mathcal{C}^{**},
 \qquad s\mathcal{D}^{**}\subseteq I=sI\subseteq s\mathcal{D}^{**}.
\]
For $d\in\mathcal{D}^{**}$, both $ds$ and $sd$ belong to $I$,
whence $ds=sds=sd$. Thus $s$ is central in both biduals and
$s\mathcal{C}^{**}=I=s\mathcal{D}^{**}$. Finally, $r\leq s$ and \eqref{eq:pr} give
$\norm{Xs}=a$ and $\norm{Ys}=b$.

\smallskip
For any common central summand $s\mathcal{C}^{**}=s\mathcal{D}^{**}$,
the common algebra is a two-sided ideal of both biduals. By
Lemma~\ref{lem:bidual}, $ps=qs$, so $pqs=ps$ and $qps=qs$. Hence
\begin{equation}\label{eq:onsummand}
            zs=\Phi(pqs)=Xs=Ys=\Phi(qps)=z^*s .
\end{equation}
If \eqref{eq:nonscalar} holds, then $a=b=\norm{zs}$. Thus
$\sqrt{ab}\leq\norm z\leq\sqrt{ab}$, proving zero angle.

\smallskip
When $K=\kappa1$, $K_{\mathcal{C}}=1+\kappa X$ and $K_{\mathcal{D}}=1+\kappa Y$.
Since $X,Y$ are positive, spectral mapping gives
$k_{\mathcal{C}}=1+\kappa a$ and $k_{\mathcal{D}}=1+\kappa b$.
At zero angle we have $Xt=\widehat F_{\mathcal{C}}(Xr)=at$,
using $X\in Z(\mathcal{C})$. Commuting $X$ past the $c_i$ gives
$XT_t=aT_t$. Multiplying by $(T_t+\varepsilon1)^{-1}$ and taking
the strong limit as $\varepsilon\downarrow0$ gives $Xs=as$. By \eqref{eq:onsummand}, $Ys=as$ as well,
so \eqref{eq:summand} holds. Conversely \eqref{eq:summand}
implies \eqref{eq:nonscalar}. For any projection satisfying
\eqref{eq:summand}, \eqref{eq:onsummand} gives
$zs=as$, $z^*s=bs$, and hence $z^*zs=ab\,s$, whence $s\leq r$. The projection constructed above
dominates $r$, so it equals $r$ and is the largest such projection.

\smallskip
If $\mathcal{B}'\cap \mathcal{A}$ is finite dimensional, $z^*z$ has finite spectrum
and $r\in \mathcal{B}'\cap \mathcal{A}$ by continuous functional calculus. Then
$t\in \mathcal{B}'\cap \mathcal{C}$, $T_t\in Z(\mathcal{C})\subseteq \mathcal{B}'\cap \mathcal{A}$ and the same
argument puts $s$ in $\mathcal{A}$. Since $\mathcal{C}^{**}\cap \mathcal{A}=\mathcal{C}$ and
$\mathcal{D}^{**}\cap \mathcal{A}=\mathcal{D}$ by Hahn--Banach, we have $s\in Z(\mathcal{C})\cap Z(\mathcal{D})$.
Intersecting $s\mathcal{C}^{**}=s\mathcal{D}^{**}$ with $\mathcal{A}$ gives $s\mathcal{C}=s\mathcal{D}$.
Conversely a common central projection of $\mathcal{C},\mathcal{D}$ remains central
in the biduals, and equality of the summands passes to their
weak$^*$ closures.
\end{proof}

\begin{corollary}\label{cor:simple}
If either $Z(\mathcal{C})=\C1$ or $Z(\mathcal{D})=\C1$, then
$\alpha(\mathcal{C},\mathcal{D})=0$ if and only if $\mathcal{C}=\mathcal{D}$.
In particular, this holds if either intermediate subalgebra is simple.
\end{corollary}
\begin{proof}
By \eqref{eq:finiteness} the relative commutant $\mathcal{B}'\cap \mathcal{A}$ is
finite dimensional. At zero angle, Theorem~\ref{thm:summand} gives the common
summand in $\mathcal{C},\mathcal{D}$ themselves. Its unit must be $1$, so $\mathcal{C}=\mathcal{D}$.
The reverse implication follows from \eqref{eq:cos}.
\end{proof}

\begin{example}\label{ex:nonscalar}
The following example illustrates why the distinction between the
spectral projection $r$ and the common central projection $s$ in
the proof of Theorem~\ref{thm:summand} is necessary when the index is nonscalar,
even if the intermediate subalgebras are simple and finite dimensional. Put
$\mathcal{A}=\M_2(\C)\oplus\M_2(\C)$, $\mathcal{B}=\C1$ and
$E(x,y)=(p_0\tau_2(x)+(1-p_0)\tau_2(y))1$,
where $1/2<p_0<1$ and $\tau_2$ is the normalised trace. Take
$\mathcal{C}=\mathcal{D}=\{(x,x):x\in\M_2(\C)\}$, with expectation obtained by
putting $p_0x+(1-p_0)y$ in both coordinates. Scaled matrix units
give $K=(4I_2/p_0,4I_2/(1-p_0))$ and $K_{\mathcal{C}}=K_{\mathcal{D}}=4\cdot 1_{\mathcal{A}}$.
Here $z=X=Y=3K^{-1}$. Thus $r=(I_2,0)$, whereas the only nonzero
central projection of $\mathcal{C}$ is $1_{\mathcal{A}}$. In particular
$X\notin\mathcal{C}$ and $\Et(e_{\mathcal{C}})=4K^{-1}\notin\mathcal{C}$.
\end{example}

The index condition has a concrete interpretation for finite-dimensional subalgebras.
Take $\mathcal{B}=\C I_n\subseteq \mathcal{A}=\Mn$ and $E(x)=\tau_n(x) I_n$, where $\tau_n=n^{-1}\Tr$.
Every unital $C^*$-subalgebra is compatible via its trace-preserving expectation. Up
to unitary conjugacy, write
\[
        \mathcal{L}=\bigoplus_{\ell=1}^r
         \big(\M_{d_\ell}(\C)\otimes I_{m_\ell}\big),
             \qquad \sum_{\ell=1}^r d_\ell m_\ell=n .
\]
The matrix units of block $\ell$, multiplied by $\sqrt{n/m_\ell}$, together form an
orthonormal basis of $\mathcal{L}$ for $\tau_n$ and hence a quasi-basis for $E|_{\mathcal{L}}$. Thus on
this block $K_{\mathcal{L}}$ has value $nd_\ell/m_\ell$. Two such algebras properly containing
the scalars have zero angle precisely when they have a common matrix summand in $\Mn$
whose ratio $d_\ell/m_\ell$ is maximal in each decomposition. To see this, decompose
the common ideal from Theorem~\ref{thm:summand} into simple summands.

\begin{example}\label{ex:weights}
Consider the pairs $\mathcal{C}_m,\mathcal{D}_m$ in the introduction, where $m=1,2$
and $n=m+2$. In both pairs, the projection $s=0_2\oplus I_m$ gives
the only nonzero common direct summand. Indeed, the two masas on the
first block have no common atom. The preceding
calculation gives
\[
 K_{\mathcal{C}_m}=K_{\mathcal{D}_m}=nI_2\oplus (n/m)I_m .
\]
Thus $s$ satisfies both index conditions when $m=1$ and neither when
$m=2$.

For a direct computation of the angle, take as quasi-bases the atoms
of each algebra divided by the square roots of their normalised
traces. In the sum in \eqref{eq:qbang} the common atom contributes
$(n/m)s$. On the first block the squared overlaps are all $1/2$,
so the contribution is $(n/2)(I_n-s)$. Hence
\[
  \cos\alpha(\mathcal{C}_m,\mathcal{D}_m)
    =\frac{\max\{n/2-1,n/m-1\}}{n-1}
    =\begin{cases}
      1 &\text{if }m=1,\\
      1/3 &\text{if }m=2 .
     \end{cases}
\]
\end{example}

\Needspace{6\baselineskip}
\begin{example}\label{ex:fields}
The bidual in Theorem~\ref{thm:summand} is needed even for continuous fields of matrices. Write
\[
 R_\theta=\begin{pmatrix}\cos\theta&-\sin\theta\\
                         \sin\theta&\cos\theta\end{pmatrix}.
\]
Let $\mathcal{A}=C([0,1],\M_2(\C))$, $\mathcal{B}=C([0,1])I_2$, and apply $\tau_2$ pointwise to define
$E$. Take $\mathcal{C}=C([0,1],\Delta_2)$ and $\mathcal{D}=w\mathcal{C}w^*$, where $w(t)=R_{\pi t/4}$. Constant
matrix units scaled by $\sqrt2$ show that $\Ind(E)=4$. Similarly $K_{\mathcal{C}}=K_{\mathcal{D}}=2$, using
the two scaled diagonal units and their conjugates. The pointwise diagonal
expectations give compatibility.

At $t=0$ the two quasi-bases agree. Evaluation at zero in \eqref{eq:qbang} therefore
gives a lower bound of one for the cosine. Yet the fibres of $\mathcal{C}$ and $\mathcal{D}$ are distinct
at every $t>0$ and their intersection there is scalar. Hence $\mathcal{C}\cap \mathcal{D}=\mathcal{B}$ by
continuity. The only nonzero projection of $\mathcal{B}$ is $1$, which does not give a common
summand.
\end{example}

\section{Perturbations and sharp angle bounds}\label{sec:perturb}

For subalgebras $\mathcal{L},\mathcal{M}$ of a common $C^*$-algebra, write $(\mathcal{L})_1$
and $(\mathcal{M})_1$ for their closed operator-norm unit balls. We use
\begin{align*}
 \dkk(\mathcal{L},\mathcal{M})&=\max\left\{\sup_{x\in(\mathcal{L})_1}\inf_{y\in(\mathcal{M})_1}\norm{x-y},
                         \sup_{y\in(\mathcal{M})_1}\inf_{x\in(\mathcal{L})_1}\norm{y-x}\right\},\\
 \dcb(\mathcal{L},\mathcal{M})&=\sup_{j\ge1}\dkk(\M_j(\mathcal{L}),\M_j(\mathcal{M})).
\end{align*}
Both distances lie in $[0,1]$ \cite{KK,Dickson}.
Retain the notation of Section~\ref{sec:prelim} and put
$\sigma=\sin\alpha(\mathcal{C},\mathcal{D})$.

\Needspace{8\baselineskip}
\begin{theorem}\label{th:main}
Let $E\colon \mathcal{A}\to \mathcal{B}$ have finite Watatani index with
$\kappa=\norm{\Ind(E)}$. If the compatible intermediate subalgebras
$\mathcal{C},\mathcal{D}$ properly contain $\mathcal{B}$ and $Z(\mathcal{C})=Z(\mathcal{D})=\C1$, then
\begin{equation}\label{eq:main}
 \frac{\sigma}{\sqrt{2\kappa}}\leq\dkk(\mathcal{C},\mathcal{D})
                  \leq\dcb(\mathcal{C},\mathcal{D})\leq2\kappa\sigma .
\end{equation}
\end{theorem}

\begin{proof}
Write $d=\dkk(\mathcal{C},\mathcal{D})$ and put
$\ell=\max\{k_{\mathcal{C}},k_{\mathcal{D}}\}$, where
$k_{\mathcal L}=\norm{\Ind(E|_{\mathcal L})}$.
For $x\in\mathcal C$ and $y\in\mathcal D$ we have
$(1-e_{\mathcal D})x=(1-e_{\mathcal D})(x-y)$.
The projection is contractive in the module norm, which is
bounded by the algebra norm. Scaling the unit-ball estimate
for $d$ and applying \eqref{eq:pp} to $E|_{\mathcal C}$ gives
\[
  \norm{(1-e_{\mathcal{D}})x}_E
        \leq \inf_{y\in \mathcal{D}}\norm{x-y}\leq d\norm x
        \leq \sqrt{k_{\mathcal{C}}}\,d\norm x_E .
\]
Hence $\norm{(1-e_{\mathcal{D}})e_{\mathcal{C}}}\leq\sqrt{k_{\mathcal{C}}}\,d$. The symmetric estimate
and the identity $\norm{P-Q}=\max(\norm{(1-Q)P},\norm{(1-P)Q})$
for projections give
\begin{equation}\label{eq:gap}
               \norm{p-q}=\norm{e_{\mathcal{C}}-e_{\mathcal{D}}}\leq\sqrt\ell\,d .
\end{equation}
The scalar-centre assumptions give
$K_{\mathcal C}=k_{\mathcal C}1$ and $K_{\mathcal D}=k_{\mathcal D}1$.
Thus $X=(k_{\mathcal C}-1)K^{-1}$ and $Y=(k_{\mathcal D}-1)K^{-1}$
are nonnegative multiples of the same positive element. Hence
$\norm{X+Y}=a+b$ even if $K$ is nonscalar. Consequently
\begin{align*}
 \ell d^2&\geq\norm{\Et((p-q)^2)}
      =\norm{X+Y-z-z^*}\\
    &\geq a+b-2\sqrt{ab}\cos\alpha(\mathcal{C},\mathcal{D})
      \geq\max(a,b)\sigma^2 .
\end{align*}
For the last inequality, subtract $a\sigma^2$ from the preceding
expression to get $(\sqrt b-\sqrt a\cos\al)^2$, then interchange
$a$ and $b$. Put $m=\max(a,b)$. Since $m=(\ell-1)\norm{K^{-1}}$,
$\norm{K^{-1}}\geq1/\kappa$ and $m\geq1/\kappa$, we have
$\ell\leq1+\kappa m\leq2\kappa m$. This proves the lower estimate.

\smallskip
For the directed estimate from $\mathcal{C}$ to $\mathcal{D}$, only $Z(\mathcal{C})=\C1$
is needed. By \eqref{eq:finiteness}, $\mathcal{B}'\cap \mathcal{A}$ is finite
dimensional. Let $r_0=\mathbf1_{\{\norm z^2\}}(zz^*)\in \mathcal{B}'\cap \mathcal{A}$,
the nonzero top spectral projection. If $z=0$, the spectrum
of $zz^*$ is $\{0\}$, so $r_0=1$. Set
$w=z^*r_0/b$ and $H=pr_0-qw$.
Since $Y\leq b1$ and $r_0Xr_0\leq ar_0$,
\begin{align*}
 0\leq\Et(H^*H)
  &=r_0Xr_0-r_0zw-w^*z^*r_0+w^*Yw\\
  &\leq r_0Xr_0-b^{-1}r_0zz^*r_0
   =r_0Xr_0-a(1-\sigma^2)r_0
   \leq \sigma^2 r_0Xr_0 .
\end{align*}
The last inequality follows from $r_0Xr_0\leq ar_0$.
Thus $\norm H^2\leq\kappa\sigma^2\norm{r_0Xr_0}$ by \eqref{eq:dual}
and \eqref{eq:pp}. Put $R=(1-e_{\mathcal{D}})H=(1-e_{\mathcal{D}})e_{\mathcal{C}}r_0$,
$t=F_{\mathcal{C}}(r_0)$ and $\tau=\norm t$. The identity $e_{\mathcal{C}} r_0 e_{\mathcal{C}}=t e_{\mathcal{C}}$
gives
\[
 \tau\geq\norm{e_{\mathcal{C}}r_0e_{\mathcal{C}}}=\norm{r_0e_{\mathcal{C}}r_0}
        \geq\norm{\Et(r_0e_{\mathcal{C}}r_0)}\geq\norm{r_0 X r_0}.
\]
By \eqref{eq:interPP}, $t\geq r_0/\kappa$, so $\tau\geq1/\kappa$.
Since $t\in \mathcal{B}'\cap \mathcal{C}$, its top spectral projection
$f=\mathbf1_{\{\tau\}}(t)\in \mathcal{B}'\cap \mathcal{C}$ is nonzero. Now
\[
 RR^*=(1-e_{\mathcal{D}})t e_{\mathcal{C}}(1-e_{\mathcal{D}})\geq
                 \tau(1-e_{\mathcal{D}})f e_{\mathcal{C}}(1-e_{\mathcal{D}}),
\]
as $e_{\mathcal{C}}$ commutes with $\mathcal{C}$. Hence
$\beta=\norm{(1-e_{\mathcal{D}})f e_{\mathcal{C}}}\leq\norm H/\sqrt\tau
\leq\sqrt\kappa\,\sigma$.

\smallskip
Choose a quasi-basis $(c_i)$ of $E|_{\mathcal{C}}$ containing $1$.
By \eqref{eq:central}, $T_f=\mu1$ with $\mu>0$.
The column $V=(f c_i^*/\sqrt\mu)_i$ satisfies $V^*V=1$.
For $y\in f\mathcal{C}$, the module identity
$y-F_{\mathcal{D}}(y)=(1-e_{\mathcal{D}})f e_{\mathcal{C}} y$ gives the order inequality
\[
 E((y-F_{\mathcal{D}}(y))^*(y-F_{\mathcal{D}}(y)))\leq\beta^2 E(y^*y).
\]
Indeed, the adjointable operator on the right of the module identity
has $T^*T\leq\beta^2 1$ for $T=(1-e_{\mathcal{D}})f e_{\mathcal{C}}$.
For a column $U$ with entries in $f\mathcal{C}$, summing over the
entries and using \eqref{eq:pp} gives
\[
 (U-F_{\mathcal{D}}(U))^*(U-F_{\mathcal{D}}(U))
      \leq\kappa\beta^2 E(U^*U)\leq\kappa\beta^2\norm U^2 1 .
\]
Thus $\norm{U-F_{\mathcal{D}}(U)}\leq\sqrt\kappa\,\beta\norm U$.
Expectations act entrywise on columns and are contractive by
complete positivity. For $x\in(\mathcal{C})_1$ apply this estimate to
$V$ and $Vx$. Then $F_{\mathcal{D}}(V)^*F_{\mathcal{D}}(Vx)\in(\mathcal{D})_1$ and
\[
 \norm{x-F_{\mathcal{D}}(V)^*F_{\mathcal{D}}(Vx)}
 \leq \norm{V-F_{\mathcal{D}}(V)}+\norm{Vx-F_{\mathcal{D}}(Vx)}
 \leq 2\kappa\sigma .
\]
Interchanging $\mathcal{C},\mathcal{D}$ proves the reverse estimate. At level $j$
the quasi-bases are $I_j\otimes c_i$ and their analogues.
The index and mixed terms are amplified by $I_j$ by \eqref{eq:mix},
so both $\kappa$ and the angle are unchanged. The matrix algebras
over $\mathcal{C},\mathcal{D}$ still have scalar centres. This proves \eqref{eq:main}.
\end{proof}

\subsection*{A unitary in the relative commutant}
The matrix estimate permits a direct version of the averaging
argument of Ino and Watatani \cite{IW} and Dickson \cite{Dickson}.
Write $\Un(\mathcal{L})$ for
the unitary group of a unital algebra $\mathcal{L}$.

\begin{lemma}\label{lem:unitary}
Let $\mathcal{B}_0\subseteq \mathcal{C}_0,\mathcal{D}_0\subseteq \mathcal{A}_0$ be unital inclusions with
a faithful expectation $F\colon \mathcal{A}_0\to \mathcal{D}_0$. Suppose a row
$U=(u_i)_{i=1}^l$ over $\mathcal{C}_0$ satisfies $UU^*=1$ and for each
$x\in \mathcal{C}_0$ there is $M_x\in\M_l(\mathcal{B}_0)$ with
$xU=UM_x$ and $U^*x=M_xU^*$. If $\gamma=\dcb(\mathcal{C}_0,\mathcal{D}_0)<1/11$,
there is $v\in\Un(\mathcal{B}_0'\cap \mathcal{A}_0)$ with $v\mathcal{C}_0v^*=\mathcal{D}_0$ and
$\norm{v-1}\le20\gamma$.
\end{lemma}
\begin{proof}
Complete $\mathcal{A}_0$ for the Hilbert $\mathcal{D}_0$-module
inner product $F(x^*y)$. Faithfulness makes the left action
injective. Let $e$ be the projection induced by $F$ and work in
the unital algebra $C^*(\mathcal{A}_0,e)$ of adjointable operators
generated by the left action and $e$. Put
$e^{(l)}=\diag(e,\ldots,e)$ and $T=Ue^{(l)}U^*$. Then $0\le T\le1$.
Since $e^{(l)}$ commutes with $M_x$, we have
$xT=UM_xe^{(l)}U^*=Ue^{(l)}M_xU^*=Tx$. Approximate
$U$ by a row contraction over $\mathcal{D}_0$ within $\gamma+\ee$ by padding
with zero rows and extracting the first row of the approximant.
Write $Z$ for the difference of the rows. Since the approximating
row intertwines $e^{(l)}$ and $e$,
\[
 Ue^{(l)}-eU=Ze^{(l)}-eZ
   =(1-e)Ze^{(l)}-eZ(1-e^{(l)}).
\]
The two blocks act between orthogonal summands in both domain
and range. The norm of their difference is therefore at most $\norm Z$. Multiplying
by $U^*$ and letting
$\ee\downarrow0$ gives $\norm{T-e}\leq\gamma$. The spectral projection $P=\mathbf1_{[1/2,1]}(T)$
commutes with $\mathcal{C}_0$ and $\norm{P-e}\le2\gamma$ by spectral calculus, since the
spectrum of $T$ lies within $\gamma$ of $\{0,1\}$.

For projections $P,Q$ at distance $d<1$, the invertible element
$QP+(1-Q)(1-P)$ intertwines $P,Q$ and has distance $d$ from $1$.
Its polar unitary has distance at most $2d$ from $1$ since its modulus
has spectrum in $[1-d,1+d]$. Taking $Q=e$ gives a unitary $w$
commuting with $\mathcal{B}_0$, with $wPw^*=e$ and $\norm{w-1}\le4\gamma$.
Consequently $w \mathcal{C}_0 w^*$ commutes with $e$, and
\[
             \theta(x)e=e w x w^* e \qquad(x\in \mathcal{C}_0)
\]
defines a unital $*$-homomorphism into $\mathcal{D}_0$ fixing $\mathcal{B}_0$.
Indeed $e C^*(\mathcal{A}_0,e)e=\mathcal{D}_0e$ and $y\mapsto ye$ is a faithful
$*$-homomorphism on $\mathcal{D}_0$. Hence it is completely isometric.
Since $exe=F(x)e$, compression of $wxw^*-x$ at every matrix
level gives $\norm{\theta-F|_{\mathcal{C}_0}}_{\mathrm{cb}}\leq
2\norm{w-1}\leq8\gamma$.
Approximating contractions over $\mathcal{C}_0$ by contractions over $\mathcal{D}_0$
gives $\norm{F|_{\mathcal{C}_0}-\id}_{\mathrm{cb}}\le2\gamma$.
Here the map norms are suprema over all matrix levels.
Thus $\norm{\theta-\id|_{\mathcal{C}_0}}_{\mathrm{cb}}\leq10\gamma$
as maps into $\mathcal{A}_0$. For $y\in(\mathcal{D}_0)_1$, choose $x\in(\mathcal{C}_0)_1$
with $\norm{x-y}\leq\gamma+\ee$. Then
$\norm{y-\theta(x)}\leq11\gamma+\ee$. Since $11\gamma<1$,
Hahn--Banach gives $\theta(\mathcal{C}_0)=\mathcal{D}_0$. Indeed a proper closed
subspace of $\mathcal{D}_0$ is annihilated by a norm-one functional, so
the supremum of the distances to it over $(\mathcal{D}_0)_1$ is one.

Finally $S=\sum_i\theta(u_i)u_i^*$ belongs to $\mathcal{A}_0$ and
$\norm{S-1}\leq\norm{(\theta(u_i)-u_i)_i}\norm{U^*}
\leq10\gamma<1$. Applying $\theta$ entrywise to $U$ and using
$\theta|_{\mathcal{B}_0}=\id$ gives
\[
  \theta(x)S=\theta(U)M_xU^*=\theta(U)U^*x=Sx .
\]
The polar unitary $v$ of $S$
has the same intertwining property since $S^*S$ commutes with
$\mathcal{C}_0$. In particular $v\in \mathcal{B}_0'\cap \mathcal{A}_0$. The estimate for polar
unitaries used above gives $\norm{v-1}\le20\gamma$.
\end{proof}

\Needspace{9\baselineskip}
\begin{corollary}\label{cor:conj}
Under the hypotheses of Theorem~\ref{th:main}, if
\[
                         \sin\al<1/(22\kappa),
\]
then some $v\in\Un(\mathcal{B}'\cap \mathcal{A})$ satisfies
$v \mathcal{C} v^*=\mathcal{D}$ and $\norm{v-1}\le40\kappa\sin\al$.
Consequently, if no unitary in $\mathcal{B}'\cap\mathcal{A}$
conjugates $\mathcal{C}$ onto $\mathcal{D}$, then
$\sin\al\geq 1/(22\kappa)$.
\end{corollary}
\begin{proof}
Use $U=(c_i/\sqrt{k_{\mathcal{C}}})_i$ and $M_x=[E(c_i^*x c_j)]_{ij}$.
Then $UU^*=1$ since $K_{\mathcal{C}}=k_{\mathcal{C}}1$. The two identities in
\eqref{eq:qb}, applied to $xc_j$ and $c_i^*x$ respectively, give
$xU=UM_x$ and $U^*x=M_xU^*$. Theorem~\ref{th:main} gives
$\dcb(\mathcal{C},\mathcal{D})\leq2\kappa\sin\al<1/11$. Use Lemma~\ref{lem:unitary}
with the faithful expectation $F_{\mathcal{D}}$.
\end{proof}

\Needspace{9\baselineskip}
\noindent\emph{Rigidity for irreducible inclusions.}
Suppose that $\mathcal{B}'\cap\mathcal{A}=\C1$.
For every intermediate subalgebra $\mathcal{L}$ we have
$Z(\mathcal{L})\subseteq\mathcal{B}'\cap\mathcal{A}=\C1$.
Moreover, every unitary in the relative commutant acts trivially
by conjugation. Corollary~\ref{cor:conj} therefore gives
\[
 \mathcal{C}\ne\mathcal{D}
 \quad\Longrightarrow\quad
 \sin\alpha(\mathcal{C},\mathcal{D})\geq\frac{1}{22\kappa}
 \qquad (\kappa=\norm{\Ind(E)})
\]
for any two compatible intermediate $C^*$-subalgebras properly
containing $\mathcal{B}$. Thus the interior angle is bounded
away from zero uniformly over irreducible inclusions of bounded
index. The estimate requires no minimality assumption.
Theorem~\ref{thm:irredgap} below gives the uniform estimate $\pi/4<\al$.

In particular, the bound applies to all distinct intermediate
subfactors properly containing $\mathcal{N}$ in an irreducible
finite-index inclusion $\mathcal{N}\subseteq\mathcal{M}$ of
$\mathrm{II}_1$ factors, with $\kappa=[\mathcal{M}:\mathcal{N}]$.
Here one must distinguish the interior angle $\alpha$ of Bakshi
and Gupta \cite[Definition~5.1 and Remark~5.2(4)]{BG} from the
tracial angle $\theta$ of Bakshi et al.\
\cite[Definition~2.2]{BDLR}. The two angles agree for irreducible
inclusions. For reducible inclusions they can differ even when
both are defined using the same trace-preserving expectation
(Example~\ref{ex:index}). The next corollary compares them and
characterises equality.

\begin{corollary}\label{cor:trace}
Let $\mathcal{N}\subseteq\mathcal{M}$ be an inclusion of $\mathrm{II}_1$
factors with $[\mathcal{M}:\mathcal{N}]=\kappa<\infty$.
Let $\mathcal{P},\mathcal{Q}$ be intermediate subfactors properly
containing $\mathcal{N}$. Let $E$ be the trace-preserving expectation
onto $\mathcal{N}$ and $\Et$ its dual. Put
\[
 p=e_{\mathcal{P}}-e_{\mathcal{N}},\qquad
 q=e_{\mathcal{Q}}-e_{\mathcal{N}},\qquad
 z=\Et(pq)\in\mathcal{N}'\cap\mathcal{M}.
\]
For the interior angle $\alpha$ associated with $E$ and the
tracial angle $\theta$ we have
\[
 \alpha\leq\theta,\qquad
 \alpha=\theta\quad\Longleftrightarrow\quad z\in\C1 .
\]
In particular, the two angles agree if the inclusion is irreducible.
Moreover,
\[
 \frac{\sin\theta}{\sqrt{2\kappa}}
 \leq \dkk(\mathcal{P},\mathcal{Q})\leq \dcb(\mathcal{P},\mathcal{Q})
 \leq 2\kappa\sin\alpha\leq 2\kappa\sin\theta .
\]
If $\sin\alpha<1/(22\kappa)$, then $\mathcal{P}$ and
$\mathcal{Q}$ are conjugate by a unitary $v\in\mathcal{N}'\cap\mathcal{M}$
with $\norm{v-1}\leq40\kappa\sin\alpha$.
\end{corollary}
\begin{proof}
The trace-preserving expectation has a finite Pimsner--Popa basis
and Watatani index $\kappa1$. The normalised trace on the basic
construction is $\tau_1=\tau\circ\Et$, where $\tau$ is the normalised
trace of $\mathcal{M}$ \cite{Jones,PP}. The trace-preserving
expectations onto both intermediate subfactors are compatible. By \eqref{eq:XY},
$\Et(p)=a1$ and $\Et(q)=b1$, so $a=\tau_1(p)$ and $b=\tau_1(q)$.
Since $\tau_1(pq)=\tau_1(pqp)\geq0$, the definitions give
\[
 0\leq\cos\theta
 =\frac{\tau_1(pq)}{\sqrt{ab}}
 =\frac{\tau(z)}{\sqrt{ab}}\leq\frac{\norm z}{\sqrt{ab}}
 =\cos\alpha .
\]
Thus $\alpha\leq\theta$. Equality forces $\tau(z)=\norm z$, whence
\[
 0\leq\tau\big((z-\tau(z)1)^*(z-\tau(z)1)\big)
 =\tau(z^*z)-|\tau(z)|^2\leq\norm z^2-|\tau(z)|^2=0 .
\]
Faithfulness gives $z=\tau(z)1$. Conversely, if $z$ is scalar,
then $\tau(z)\geq0$ gives $\tau(z)=\norm z$. This proves the
criterion, since $z\in\mathcal{N}'\cap\mathcal{M}$ by bimodularity.

Put $\ell=\max\{[\mathcal{P}:\mathcal{N}],[\mathcal{Q}:\mathcal{N}]\}$.
By \eqref{eq:gap},
\[
 \ell\dkk(\mathcal{P},\mathcal{Q})^2
 \geq \tau_1((p-q)^2)
 =a+b-2\sqrt{ab}\cos\theta
 \geq \max\{a,b\}\sin^2\theta .
\]
The last inequality follows by completing the square in each
variable. Since $\ell\leq2\kappa\max\{a,b\}$ as in the proof of
Theorem~\ref{th:main}, this proves the lower bound. The upper
bounds and the conjugacy assertion follow from that theorem,
$\alpha\leq\theta$ and Corollary~\ref{cor:conj}.
\end{proof}

\begin{example}[The index dependence is necessary]\label{ex:index}
Let $m\geq2$, $\mathcal{A}=\M_2(\C)\otimes\M_m(\C)$, $\mathcal{B}=\C1$, and
$E=\tau_2\otimes\varphi$ with the scalar output identified with $\mathcal{B}$.
Here $\tau_2$ is the normalised trace and $\varphi$ is a faithful
state with diagonal density $(p_1,\ldots,p_m)$ relative to the
unnormalised trace, with $p_1=\epsilon\le1/2$.
Set
\[
 J=I_m-2E_{11},\quad U=\diag(I_m,J),\quad
 \mathcal{C}=\M_2(\C)\otimes I_m,\qquad \mathcal{D}=U\mathcal{C}U^*.
\]
Both are compatible, since $U$ commutes with the density and the
slice map onto $\mathcal{C}$ preserves $E$. The restricted indices are both
$4$, whereas $\kappa=4\sum_j p_j^{-1}$, by using the matrix units
of the second factor divided by $\sqrt{p_j}$ in column $j$,
tensored with the scaled units $\sqrt2 E_{ab}$ of the first factor.

The element $E_{12}\otimes J$ of $\mathcal{D}$ has distance one from $\mathcal{C}$ by
compression to the $(1,2)$ block, since $\inf_\lambda\norm{J-\lambda I_m}=1$.
Take $d_{ij}=\sqrt2\,U(E_{ij}\otimes I_m)U^*$. This family is a
quasi-basis for $E|_{\mathcal{D}}$. Summing first over the quasi-basis of
$E|_{\mathcal{C}}$ in \eqref{eq:mix}, the term before subtracting $1$ is
\[
 \sum_{i,j} F_{\mathcal{C}}(d_{ij})d_{ij}^*
       =2I_2\otimes (I_m+(1-2\epsilon)J).
\]
Indeed the two diagonal terms sum to $2I$ and the off-diagonal
terms contribute $2(1-2\epsilon)I_2\otimes J$.
Subtracting $1$ gives norm $3-4\epsilon$, so
\[
       \dkk(\mathcal{C},\mathcal{D})=1,\qquad \cos\al=1-4\epsilon/3.
\]
For $m=2$ and $\epsilon\downarrow0$ the pair stays fixed and only $E$ changes. Any
universal coefficient multiplying
$\sin\al$ in an upper bound for $\dkk$ must therefore grow at least
as fast as $\sqrt\kappa$ along this sequence, since
$\kappa\sim4/\epsilon$ and $\sin^2\al\sim8\epsilon/3$.

For a tracial example
take $p_j=1/m$ and let $m\to\infty$. Tensoring all four algebras
with a fixed $\mathrm{II}_1$ factor gives the same phenomenon for
intermediate subfactors. Slicing by its trace preserves the lower bound for the
distance, and the quasi-bases tensor with the identity. Taking the
normalised trace of the mixed sum after subtracting $1$ gives
\[
       \cos\theta=\frac{1+2(1-2/m)^2}{3},\qquad
       \cos\alpha=1-\frac4{3m}.
\]
Thus $\cos\alpha-\cos\theta=4(m-2)/(3m^2)$, so $\alpha<\theta$
for $m>2$. This explains the distinction
between the two angles in Corollary~\ref{cor:trace}.
\end{example}

\subsection*{The trace on the second relative commutant}

For inclusions of simple unital $C^*$-algebras of finite
Watatani index, Bakshi and Gupta
\cite[Proposition~2.21]{BG} constructed a consistent family
of faithful tracial states on the higher relative commutants
using minimal conditional expectations. We show that, in the
irreducible setting, the simplicity assumption can be dispensed
with at the level of the second relative commutant. Our proof
relies only on the quasi-basis identities and the properties
of the basic construction.

\Needspace{9\baselineskip}
\begin{proposition}\label{prop:secondtrace}
Let $\mathcal B\subseteq\mathcal A$ be an irreducible unital
inclusion with a conditional expectation $E$ of finite Watatani
index $\kappa1$. Then $\mathcal S=\mathcal B'\cap\mathcal A_1$
is finite dimensional and the dual expectation determines a
faithful tracial state $\omega$ on $\mathcal S$ by
\[
 \Et(T)=\omega(T)1\qquad(T\in\mathcal S).
\]
In particular, $\kappa\omega(e_{\mathcal L})=k_{\mathcal L}$
for every compatible intermediate subalgebra $\mathcal L$.
\end{proposition}

\begin{proof}
By bimodularity, $\Et(\mathcal S)\subseteq
\mathcal B'\cap\mathcal A=\C1$, giving a faithful state $\omega$.
For $T\in\mathcal S_+$, \eqref{eq:pp} gives
$T\leq\kappa\omega(T)1$. Thus $\mathcal S$ is finite dimensional
by the argument of \eqref{eq:finiteness}.

Let $(\lambda_i)$ be a quasi-basis for $E$. The calculation in
\eqref{eq:central} shows that $\sum_i\lambda_i T\lambda_i^*$
commutes with $\mathcal A$ for every $T\in\mathcal S$.
Moreover, $\mathcal A'\cap\mathcal A_1=\C1$. Indeed, any $R$
in this commutant satisfies $R(x)=xR(1)$ for $x\in\mathcal A$,
and right $\mathcal B$-linearity gives
$R(1)\in\mathcal B'\cap\mathcal A$. Applying $\Et$ therefore gives
\[
 \sum_i\lambda_i T\lambda_i^*=\kappa\omega(T)1.
\]

The quasi-bases $(\sqrt\kappa\,\lambda_i e_{\mathcal B})_i$
for $\Et$ and $(\lambda_j)_j$ for $E$ give a quasi-basis
$(u_r)_r=(\sqrt\kappa\,\lambda_i e_{\mathcal B}\lambda_j)_{i,j}$
for $F=E\circ\Et$. Hence
\[
 \sum_r u_r T u_r^*
 =\kappa\sum_i\lambda_i e_{\mathcal B}
 \Big(\sum_j\lambda_j T\lambda_j^*\Big)e_{\mathcal B}\lambda_i^*
 =\kappa^2\omega(T)1.
\]
To see why this forces traciality
(cf.~\cite[Theorem~2.12.3]{Wat}), put
$\nu(T)=\sum_r u_r F(Tu_r^*)$. For $X\in\mathcal A_1$,
\[
 F(X\nu(T))=\sum_r F(Xu_r)F(Tu_r^*)=F(TX),
\]
since $T$ commutes with $\mathcal B$. For $b\in\mathcal B$,
both $F(Xb\nu(T))$ and $F(X\nu(T)b)$ equal $F(TX)b$.
Faithfulness of $F$ gives $\nu(T)\in\mathcal S$.

For $S,T\in\mathcal S$, expand $Tu_r^*$ using \eqref{eq:qb}
for $F$ and move the coefficients past $S$. This gives
\[
 \begin{aligned}
 \kappa^2\omega(ST)1
 &=\sum_{r,s}u_r S F(Tu_r^*u_s)u_s^*\\
 &=\sum_{r,s}u_r F(u_r^*u_s\nu(T))S u_s^*\\
 &=\sum_s u_s\nu(T)S u_s^*
 =\kappa^2\omega(\nu(T)S)1.
 \end{aligned}
\]
Also, $F(TS)=F(S\nu(T))$ gives $\omega(TS)=\omega(S\nu(T))$. Hence $Y=T-\nu(T)$ satisfies
$\omega(YS)=-\omega(SY)$ for all $S\in\mathcal S$.
Taking $S=Y^*$ gives $\omega(YY^*)+\omega(Y^*Y)=0$,
whence $Y=0$ by faithfulness. Thus $\omega$ is
tracial, and the formula for $e_{\mathcal L}$ follows from
\eqref{eq:inter}.
\end{proof}

\subsection*{Sharp angle bounds for irreducible inclusions}

Bakshi et al.\ \cite[Theorem~3.6]{BDLR} proved the
$\pi/3$ separation for distinct minimal intermediate subfactors
of an irreducible finite-index inclusion of $\mathrm{II}_1$ factors.
Bakshi and Gupta \cite[Theorem~5.17]{BG} proved the analogous result
for irreducible inclusions of simple unital $C^*$-algebras.
We extend the separation estimate to all incomparable pairs. For such a pair the intersection
$\mathcal R=\mathcal C\cap\mathcal D$ may properly contain
$\mathcal B$, and changing the base to $\mathcal R$ can change
the angle. We keep the original base $\mathcal B$ throughout,
so that each subalgebra is represented by a single vector in
Section~\ref{sec:count}.

\Needspace{14\baselineskip}
\begin{theorem}\label{thm:irredgap}
Let $\mathcal B\subseteq\mathcal A$ be an irreducible unital
inclusion with a conditional expectation $E$ of finite Watatani
index $\kappa1$. Let $\mathcal C,\mathcal D$ be distinct
compatible intermediate $C^*$-subalgebras properly containing
$\mathcal B$. Then
\[
 \sin^2\al\geq\frac{\kappa}{2(\kappa-1)}.
\]
Equality holds precisely when, up to interchange,
$\mathcal C=\mathcal A$ and $\Ind(F_{\mathcal D})=2\cdot1_{\mathcal{A}}$.

If $\mathcal C$ and $\mathcal D$ are incomparable, then
\[
 \cos\al\leq\frac{\kappa-4}{2(\kappa-2)}.
\]
Equality holds precisely when
$\Ind(F_{\mathcal C})=\Ind(F_{\mathcal D})=2\cdot1_{\mathcal{A}}$.

In particular, $\al>\pi/4$ in general and $\al>\pi/3$ for
incomparable pairs. Both constants are optimal even for pairs
of proper intermediate subfactors of a $\mathrm{II}_1$ factor.
\end{theorem}

\begin{proof}
\emph{The index gap and comparable pairs.}
By irreducibility, every intermediate subalgebra has scalar
centre. For compatible $\mathcal L\subsetneq\mathcal H$,
applying \eqref{eq:interPP} inside $\mathcal H$ gives
\[
 \Ind(F_{\mathcal L}|_{\mathcal H})=t1,
 \qquad t=k_{\mathcal H}/k_{\mathcal L}.
\]
Let $e$ and $G_1$ be the Jones projection and the dual
expectation for $F_{\mathcal L}|_{\mathcal H}$, respectively.
Since $1-e\ne0$, it follows from \eqref{eq:pp} and
\eqref{eq:dual} that
\[
 1-e\leq tG_1(1-e)=(t-1)1,
\]
whence $t\geq2$. In particular, $2\leq k_{\mathcal L}\leq
\kappa/2$ whenever
$\mathcal B\subsetneq\mathcal L\subsetneq\mathcal A$.

Put $P=e_{\mathcal C}$, $Q=e_{\mathcal D}$,
$c=k_{\mathcal C}$ and $d=k_{\mathcal D}$. Assume $c\geq d$.
Then $\mathcal D\ne\mathcal A$, so $2\leq d\leq\kappa/2$
and $\kappa\geq4$. If the pair is comparable, the index gap
gives $\mathcal D\subsetneq\mathcal C$ and $d\leq c/2$.
Since $PQ=Q$, \eqref{eq:inter} and \eqref{eq:cos} give
\[
 \cos^2\al=\frac{d-1}{c-1}
 \leq\frac{c-2}{2(c-1)}
 \leq\frac{\kappa-2}{2(\kappa-1)}.
\]
The identity extends \cite[Fact~2.15]{BDLR} to this setting.
Since $s\mapsto(s-2)/(2(s-1))$ is strictly increasing for
$s>1$, equality throughout holds precisely when $c=\kappa$
and $d=\kappa/2$, equivalently when $\mathcal C=\mathcal A$
and $\Ind(F_{\mathcal D})=2\cdot 1_{\mathcal{A}}$.

\smallskip
Suppose now that the pair is incomparable, so
$2\leq d\leq c\leq\kappa/2$. Let $\omega$ be the trace on
$\mathcal S=\mathcal B'\cap\mathcal A_1$ of
Proposition~\ref{prop:secondtrace}. Since
$e_{\mathcal B}\leq QPQ\leq Q$, traciality and \eqref{eq:cos} give
\[
 1\leq\lambda:=\kappa\omega(PQ)=\kappa\omega(QPQ)\leq d,
 \qquad \cos\al=\frac{\lambda-1}{\sqrt{(c-1)(d-1)}}.
\]

We show that $\lambda\leq d/2$. The key is to consider
$\spn(\mathcal D\mathcal C)$ as a right $\mathcal C$-module.
For related product-space arguments, see
\cite[Lemma~3.4 and proof of Proposition~3.5]{BDLR} and 
\cite[Propositions~5.15--5.16]{BG}.
Choose a quasi-basis $(v_j)$ for $E|_{\mathcal D}$ and put
$T=\sum_j v_j P v_j^*$.
For $y\in\mathcal D$, the quasi-basis identities and the
commutation of $P$ with $\mathcal B$ give
\[
 yT=\sum_{i,j}v_i P E(v_i^*yv_j)v_j^*
    =\sum_i v_i P v_i^*y=Ty.
\]
Thus $T\in\mathcal S$. Moreover, the formula
$T(a)=\sum_j v_j F_{\mathcal C}(v_j^*a)$ shows that $T$ is
right $\mathcal C$-linear. Since $P$ is right $\mathcal B$-linear,
$Pv_je_{\mathcal B}=F_{\mathcal C}(v_j)e_{\mathcal B}$.
Taking adjoints and using \eqref{eq:inter} and \eqref{eq:dual}, we get
\[
 T(1)=\sum_j v_j F_{\mathcal C}(v_j^*)
 =\kappa\Et(QP)=\lambda1.
\]
Hence $T(yx)=yT(1)x=\lambda yx$ for $y\in\mathcal D$ and
$x\in\mathcal C$. Since $T$ maps into the span of these
products, $T^2=\lambda T$. As $T\geq0$, $V=T/\lambda$ is a projection
fixing both $\mathcal C$ and $\mathcal D$. By bimodularity,
$\Et(T)=\sum_j v_j\Et(P)v_j^*=(cd/\kappa)1$, so
\begin{equation}\label{eq:producttrace}
 \operatorname{ran}V=\spn(\mathcal D\mathcal C),
 \qquad V\geq P,Q,\qquad
 \kappa\omega(V)=\frac{cd}{\lambda}.
\end{equation}

Since $\mathcal D\nsubseteq\mathcal C$, the projection
$Z=V-P$ is nonzero. Both $V$ and $P$ are right
$\mathcal C$-linear, so the same holds for $Z$. Choose
$x\in\operatorname{ran}Z$ with $\norm x=1$ in the algebra
norm. Then
$Z(xF_{\mathcal C}(a))=Z(x)F_{\mathcal C}(a)=xF_{\mathcal C}(a)$
for every $a\in\mathcal A$. Thus $ZxP=xP$ and
$xPx^*=ZxPx^*Z\leq Z$ since $\norm x=1$. Applying $\Et$ gives
\[
 \frac c\kappa xx^*=x\Et(P)x^*\leq\omega(Z)1.
\]
Taking norms yields $\kappa\omega(Z)\geq c$. Consequently,
\begin{equation}\label{eq:strictproduct}
 \frac{cd}{\lambda}
 =\kappa\omega(P)+\kappa\omega(Z)\geq2c.
\end{equation}
In particular, $\lambda\leq d/2$.

\smallskip
Since $2\leq d\leq c\leq\kappa/2$, we have
\[
 \cos\al
 \leq\frac{d-2}{2\sqrt{(c-1)(d-1)}}
 \leq\frac{d-2}{2(d-1)}
 \leq\frac{\kappa-4}{2(\kappa-2)}<\frac12.
\]
Equality in the claimed bound forces $d=\kappa/2$ and
hence $c=d=\kappa/2$. Conversely, if $c=d=\kappa/2$,
then \eqref{eq:producttrace} and \eqref{eq:strictproduct} give
\[
 \kappa=2c\leq\frac{cd}{\lambda}
 =\kappa\omega(V)\leq\kappa.
\]
Thus $\lambda=\kappa/4$, giving equality. This proves the
second assertion, since $\Ind(F_{\mathcal L})=(\kappa/k_{\mathcal L})1$.
For incomparable pairs we also have
$\cos^2\al<1/4<(\kappa-2)/(2(\kappa-1))$, as $\kappa\geq4$.
Hence the first bound is strict in this case.

\smallskip
Let a finite group $G$ act outerly on a $\mathrm{II}_1$
factor $\mathcal N$. For instance, let $G$ act by left
translation on the first coordinate of the tracial von Neumann
tensor product of copies of $\M_2(\C)$ indexed by
$G\times\mathbb N$. Trace-zero unitaries supported at
$(1_G,j)$ form a central sequence, whereas each nonidentity
shift moves them a distance $\sqrt2$ in $2$-norm. The finite
tensor products over $G\times\{1,\ldots,j\}$ are invariant
and exhaust $\mathcal N$ in the weak operator topology, so the
crossed products by subgroups of $G$ are hyperfinite.

The inclusion $\mathcal N\subseteq\mathcal N\rtimes G$ is
irreducible, since a nonzero Fourier coefficient at $g\ne1_G$
of an element commuting with $\mathcal N$ would, after
normalisation, implement the action of $g$. For nontrivial
subgroups $H,K\leq G$, the subgroup crossed products are
compatible and have indices $|H|,|K|$ over $\mathcal N$.
Their Jones projections retain the Fourier coefficients
supported on $H$ and $K$, respectively. Hence
\[
 \cos\alpha(\mathcal N\rtimes H,\mathcal N\rtimes K)
 =\frac{|H\cap K|-1}{\sqrt{(|H|-1)(|K|-1)}}.
\]
See also \cite[Proposition~5.2]{GS} for proper intermediate
subgroups. Taking $G$ cyclic of order $2n$, $H=G$ and
$|K|=n\geq2$ gives equality in the first bound.
For $G$ cyclic of order $4n$, choose $K\subsetneq H$ of
orders $n$ and $2n$, respectively. Both intermediate
subfactors are proper and
$\cos^2\alpha=(n-1)/(2n-1)\to1/2$.

Finally, take $G=(\mathbb Z/2\mathbb Z)^2\times\mathbb Z/n\mathbb Z$
and let $H,K$ be the products of the two respective coordinate
subgroups of $(\mathbb Z/2\mathbb Z)^2$ with the last factor.
Then $|H|=|K|=2n$ and $|H\cap K|=n$. These incomparable pairs
attain the second bound and satisfy
$\cos\alpha=(n-1)/(2n-1)\to1/2$.
\end{proof}

\Needspace{8\baselineskip}
\begin{corollary}\label{cor:bothproper}
Under the hypotheses of Theorem~\ref{thm:irredgap}, if
$\mathcal C,\mathcal D\ne\mathcal A$, then
\[
 \sin^2\al\geq\frac{\kappa}{2(\kappa-2)} .
\]
For $\kappa>4$ equality holds precisely when,
up to interchange, $\mathcal D\subsetneq\mathcal C$ with
$k_{\mathcal C}=\kappa/2$ and $k_{\mathcal D}=\kappa/4$.
At $\kappa=4$ every such pair is incomparable and has angle $\pi/2$.
\end{corollary}
\begin{proof}
Write $u=(\kappa-4)/(2(\kappa-2))$ and assume
$c=k_{\mathcal C}\geq d=k_{\mathcal D}$. If the pair is
comparable, then $\mathcal D\subsetneq\mathcal C$ and
\[
 \cos^2\al=\frac{d-1}{c-1}
 \leq \frac{c-2}{2(c-1)}\leq u
\]
since $d\leq c/2$ and $c\leq\kappa/2$. Equality requires and
suffices that $d=c/2$ and $c=\kappa/2$. The cyclic examples of
order $4n$ attain the bound. For incomparable pairs,
$\cos^2\al\leq u^2\leq u$ and $u^2<u$ when $\kappa>4$.
If $\kappa=4$, then $c=d=2$, so only the incomparable case
can occur and $u=0$.
\end{proof}

\section{Counting compatible intermediate subalgebras}\label{sec:count}

Let $\mathcal B\subsetneq\mathcal A$ be an irreducible unital
inclusion with $\Ind(E)=\kappa1_{\mathcal{A}}$. Denote by $\mathcal L_E$ the
set of all $E$-compatible intermediate subalgebras, including
$\mathcal B$ and $\mathcal A$. We call a member of $\mathcal L_E$
\emph{proper} if it differs from both endpoints. Put
\[
 \mathcal S=\mathcal B'\cap\mathcal A_1,\qquad
 D=\dim_{\C}\mathcal S.
\]
We equip $\mathcal S$ with the faithful tracial state $\omega$
of Proposition~\ref{prop:secondtrace}.

For an irreducible inclusion of $\mathrm{II}_1$ factors
$\mathcal N\subsetneq\mathcal M$ with the trace-preserving
expectation, $\mathcal L_E=\mathcal L(\mathcal N,\mathcal M)$.
Indeed, every intermediate subfactor admits a trace-preserving
expectation. Conversely, an $E$-compatible expectation preserves
the faithful normal trace, so it is normal. Its range is
weak$^*$-closed and has scalar centre by irreducibility.

We recall the dimension estimate of Azzouz, M.~Ghosh and Palcoux
\cite[proof of Corollary~10.4 and Proposition~10.7]{AGP}.
For simple unital $C^*$-algebras, see also Bakshi et al.\ 
\cite[proof of Theorem~3.5]{BGJmeet}.
Proposition~\ref{prop:secondtrace} gives a short operator-algebraic
proof.

\Needspace{7\baselineskip}
\begin{lemma}\label{lem:dimensioncount}
We have $2\leq D\leq\kappa$.
\end{lemma}
\begin{proof}
The projections $e_{\mathcal B}$ and $1-e_{\mathcal B}$ are
nonzero and orthogonal. For the upper bound, choose an orthonormal
basis $u_1,\dots,u_D$ of $\mathcal S$ for the inner product
$\langle S,T\rangle=\omega(S^*T)$. Let $f$ be the Jones projection
for $\Et$ in the next basic construction. Since
\[
 fu_i^*u_jf=\Et(u_i^*u_j)f=\delta_{ij}f,
\]
the $u_i f u_i^*$ are mutually orthogonal projections. Since
$\Ind(\Et)=\kappa1$ by \eqref{eq:dual}, applying the next dual
expectation to $\sum_i u_i f u_i^*\leq1$ gives
$\kappa^{-1}\sum_i u_i u_i^*\leq1$. Traciality now gives
\[
 D=\sum_i\omega(u_i^*u_i)=\sum_i\omega(u_i u_i^*)\leq\kappa.
 \qedhere
\]
\end{proof}

For $j\geq1$ let $\tau_j$ be the kissing number in dimension
$j$, equivalently the largest number of unit vectors in
$\mathbb R^j$ with pairwise inner products at most $1/2$.
Set $\tau_0=0$. Theorem~\ref{thm:irredgap} gives an upper bound on the
inner products for incomparable pairs. To include the negative
of each vector we also need a lower bound.

\Needspace{8\baselineskip}
\begin{proposition}\label{prop:threecodes}
Let $\mathcal F$ be an antichain of proper members of
$\mathcal L_E$. Then
\[
 |\mathcal F|\leq\left\lfloor\frac{\tau_{D-2}}{2}\right\rfloor,
 \qquad
 |\mathcal L_E|\leq 2+3\left\lfloor\frac{\tau_{D-2}}{2}\right\rfloor .
\]
\end{proposition}
\begin{proof}
If there is no proper intermediate subalgebra, both assertions
are immediate. Otherwise $\kappa\geq4$ by the index gap, and
$D\geq3$ since $e_{\mathcal B}$, $e_{\mathcal C}-e_{\mathcal B}$
and $1-e_{\mathcal C}$ are nonzero orthogonal projections for
any proper $\mathcal C\in\mathcal L_E$.

\smallskip
Work in the real Hilbert space $\mathcal S_{\rm sa}$ with
inner product $\langle X,Y\rangle=\omega(XY)$. Set $e=e_{\mathcal B}$.
For a proper $\mathcal C\in\mathcal L_E$, let $P=e_{\mathcal C}$
and $c=k_{\mathcal C}=\kappa\omega(P)$. Put
\[
 v_{\mathcal C}=\frac{P-e}{\sqrt{\omega(P-e)}},\qquad
 w=\frac{1-e}{\sqrt{\omega(1-e)}},\qquad
 a=\langle v_{\mathcal C},w\rangle=\sqrt{\frac{c-1}{\kappa-1}} .
\]
Since $0<a<1$, the vector
$z_{\mathcal C}=(v_{\mathcal C}-aw)/\sqrt{1-a^2}$ is a unit
vector orthogonal to both $e$ and $w$. All these vectors thus
lie in a real space of dimension at most $D-2$.

\smallskip
For a second proper member $\mathcal D\ne\mathcal C$, define
$Q,d,b$ analogously to $P,c,a$, and assume $c\geq d$. Put
$\lambda=\kappa\omega(PQ)$. Since $e\leq QPQ\leq Q$ and
$\omega(PQ)=\omega(QPQ)$, we have $1\leq\lambda\leq d$. Hence
\[
 0\leq\rho=\langle v_{\mathcal C},v_{\mathcal D}\rangle
 =\cos\al=\frac{\lambda-1}{\sqrt{(c-1)(d-1)}}\leq\frac ba .
\]
It follows that
\[
 \rho'=\langle z_{\mathcal C},z_{\mathcal D}\rangle
 =\frac{\rho-ab}{\sqrt{(1-a^2)(1-b^2)}}\leq\rho ,
\]
because $\rho-ab\leq\rho(1-a^2)$ and $b\leq a$.

For the opposite bound, observe that $\lambda\geq cd/\kappa$.
For incomparable pairs this follows from $\omega(V)\leq1$ in
\eqref{eq:producttrace}. For comparable pairs $\lambda=d$.
Set $u=\sqrt{(c-1)(d-1)/((\kappa-c)(\kappa-d))}$. Substituting
$\lambda\geq1$ and $\lambda\geq cd/\kappa$ separately gives
\[
 \rho'=\frac{(\kappa-1)(\lambda-1)-(c-1)(d-1)}
 {\sqrt{(c-1)(d-1)(\kappa-c)(\kappa-d)}}
 \geq-\min\{u,1/(\kappa u)\}\geq-1/\sqrt\kappa\geq-1/2 .
\]
Here we used
$(\kappa-1)(cd/\kappa-1)-(c-1)(d-1)=-(\kappa-c)(\kappa-d)/\kappa$.

\smallskip
For distinct members of $\mathcal F$ we have $\rho<1/2$ by
Theorem~\ref{thm:irredgap}. Thus $-1/2\leq\rho'<1/2$.
The vectors $z_{\mathcal C}$ are distinct and no two are
antipodal. The lower bound ensures that the inner product
of $z_{\mathcal C}$ with $-z_{\mathcal D}$ is at most $1/2$. Consequently $\{\pm z_{\mathcal C}:\mathcal C\in\mathcal F\}$
is a kissing configuration of size $2|\mathcal F|$, proving
the first assertion.

Partition the proper members of $\mathcal L_E$ according to
$\lfloor\log_2 k_{\mathcal C}\rfloor$ modulo three.
Within one dyadic interval $[2^j,2^{j+1})$, distinct members
are incomparable by the index gap. In different intervals of
the same class, if $2^j\leq d<2^{j+1}$, then $c\geq2^{j+3}$.
Thus $c>4d$. If such a pair is comparable, the calculation
in the proof of Theorem~\ref{thm:irredgap} gives
$\rho^2=(d-1)/(c-1)<1/4$. Hence $\rho<1/2$ for every distinct
pair in a class. The preceding antipodal construction applies
to each of the three classes. Adding $\mathcal B$ and
$\mathcal A$ proves the second assertion.
\end{proof}

\Needspace{6\baselineskip}
\begin{example}[Sharpness of the antichain bound at index four]\label{ex:fourcount}
Suppose that $\kappa=4$. By the index gap, every proper
$\mathcal C\in\mathcal L_E$ has $k_{\mathcal C}=2$. Thus the
proper members of $\mathcal L_E$ form an antichain. Since
$D\leq4$ and $\tau_2=6$, the first bound in Proposition~\ref{prop:threecodes} 
gives
\[
 |\mathcal L_E|-2
 \leq\left\lfloor\frac{\tau_{D-2}}{2}\right\rfloor
 \leq3.
\]
This bound is sharp. Indeed, consider the irreducible inclusion
$\mathcal N\subseteq\mathcal N\rtimes(\mathbb Z/2\mathbb Z)^2$
arising from an outer action as in Theorem~\ref{thm:irredgap}. The three
subgroups of order two give three distinct proper intermediate
subfactors $\mathcal P_1,\mathcal P_2,\mathcal P_3$. Hence
$|\mathcal L_E|=5$.
\end{example}

\section{Tensor products and tensor powers}\label{sec:tensor}
All tensor products in this section are minimal. We distinguish
two operations. In a tensor power the pair varies in every factor.
In an amplification the two intermediate subalgebras have the same
second factor.

\subsection*{Simultaneous tensor powers}
Assume $K=\kappa1_{\mathcal{A}}$ in this subsection.
For $m\geq1$ write $\alpha_m$ for the angle of
$\mathcal{C}^{\otimes m},\mathcal{D}^{\otimes m}$ over $\mathcal{B}^{\otimes m}$ relative to
$E^{\otimes m}$. Compatibility follows by tensoring $F_{\mathcal{C}},F_{\mathcal{D}}$.

Recall that for unit vectors $\xi$ and $\eta$ in a Hilbert
space, we have
\[
 \langle\xi^{\otimes m},\eta^{\otimes m}\rangle
 =\langle\xi,\eta\rangle^m.
\]
Thus, two unit vectors making a strictly acute angle become
asymptotically orthogonal under simultaneous tensor powers.
For intermediate subalgebras, the presence of the base
algebra in the definition of the interior angle makes the
situation more subtle, since, in general,
\[
 e_{\mathcal C}^{\otimes m}-e_{\mathcal B}^{\otimes m}
 \neq (e_{\mathcal C}-e_{\mathcal B})^{\otimes m}.
\]
Nevertheless, the following proposition establishes an
analogous dichotomy for the interior angle. Zero angle is
preserved under simultaneous tensor powers, whereas every
strictly positive angle converges exponentially fast to
$\pi/2$.

\begin{proposition}\label{prop:tensor}
If $\al=0$, then $\alpha_m=0$ for every $m$. Otherwise
$\alpha_m\to\pi/2$ exponentially in the sense that
\[
 \cos\alpha_m\le
 \frac{2\rho^m}{\sqrt{(1-k_{\mathcal{C}}^{-1})(1-k_{\mathcal{D}}^{-1})}},\qquad
 \rho=\frac{1+\sqrt{(k_{\mathcal{C}}-1)(k_{\mathcal{D}}-1)}\cos\al}{\sqrt{k_{\mathcal{C}} k_{\mathcal{D}}}}<1 .
\]
\end{proposition}
\begin{proof}
Set $T=\kappa\Et(e_{\mathcal{C}}e_{\mathcal{D}})=1+\kappa z$. Tensor the quasi-bases
in \eqref{eq:qbang}. The mixed sum
before subtracting the identity becomes $T^{\otimes m}$, while
the restricted indices become $K_{\mathcal{L}}^{\otimes m}$. Since
$K_{\mathcal{L}}\geq1$, $\norm{K_{\mathcal{L}}^{\otimes m}-1}=k_{\mathcal{L}}^m-1$. Thus
\begin{equation}\label{eq:tensor}
 \cos\alpha_m=
 \frac{\norm{T^{\otimes m}-1}}
 {\sqrt{(k_{\mathcal{C}}^m-1)(k_{\mathcal{D}}^m-1)}}.
\end{equation}
For $\al=0$, \eqref{eq:pr} in Theorem~\ref{thm:summand} gives a nonzero
projection $r\in \mathcal{A}^{**}$ with $zr=ar$ and $a=b$. A normal state
supported on $r$ restricts to a state $\varphi$ of $\mathcal{A}$ with
$\varphi(T)=k_{\mathcal{C}}=k_{\mathcal{D}}$. Applying $\varphi^{\otimes m}$ gives the
required lower bound $k_{\mathcal{C}}^m-1$ for the numerator.
For positive angle, $\norm T\le 1+\kappa\norm z=\rho\sqrt{k_{\mathcal{C}} k_{\mathcal{D}}}$.
The strict inequality for $\rho$ follows from Cauchy--Schwarz on
$(1,\sqrt{k_{\mathcal{C}}-1})$ and $(1,\sqrt{k_{\mathcal{D}}-1})$ and $\cos\al<1$.
Since $\rho\sqrt{k_{\mathcal{C}}k_{\mathcal{D}}}\geq1$, the numerator is at most
$\norm T^m+1\leq2\rho^m(k_{\mathcal{C}}k_{\mathcal{D}})^{m/2}$. Divide by the denominator
and use $1-k_{\mathcal{L}}^{-m}\geq1-k_{\mathcal{L}}^{-1}>0$.
\end{proof}

\begin{example}\label{ex:tensorindex}
The scalar-index hypothesis in Proposition~\ref{prop:tensor} matters.
Let $\mathcal{A}=\C\oplus\M_2(\C)$, $\mathcal{B}=\C\oplus\C I_2$ and
$E=\id_{\C}\oplus\tau_2$, with the second output identified with
a scalar matrix. Then $K=1\oplus4I_2$. Put $\mathcal{C}=\C\oplus\Delta_2$
and $\mathcal{D}=\C\oplus R_\theta\Delta_2R_\theta^*$ for $0<\theta<\pi/4$.
By the two-dimensional computation in Theorem~\ref{thm:compare},
$\cos\alpha_1=\cos(2\theta)\in(0,1)$, since the scalar summand
contributes zero to $X,Y,z$. In the $m$-fold power, on a block
with $j$ matrix factors the ambient and restricted indices are
$4^j$ and $2^j$, respectively. Thus the two diagonal terms
in \eqref{eq:XY} have norm
$\max_{0\leq j\leq m}(2^{-j}-4^{-j})=1/4$.
On a block with $j=1$ the mixed term has norm $\cos(2\theta)/4$,
so $\cos\alpha_m\geq\cos(2\theta)$ for every $m$.
\end{example}

\subsection*{Tensoring with a common auxiliary algebra}
We now drop both the unitality and the scalar-index assumptions.
Gupta and Sharma proved stability for unital algebras and asked
whether the same holds without units \cite[Proposition~5.5 and
the question on p.~20]{GSbidual}. We give an affirmative answer.

A conditional expectation $E\colon \mathcal{A}\to \mathcal{B}$ has finite
\emph{probabilistic index} if $L E-\id_{\mathcal{A}}$ is positive for some
scalar $L\geq 1$. Its normal extension $G=E^{**}$ makes $\mathcal{M}=\mathcal{A}^{**}$
a self-dual Hilbert module over $\mathcal{N}=\mathcal{B}^{**}$. Write $e$ for
the Jones projection of $G$. On the von Neumann basic construction
there is a bounded normal positive $\mathcal{M}$-bimodule map $\Psi$ with
$\Psi(xey^*)=xy^*$ for $x,y\in \mathcal{M}$ \cite{BDH},
\cite[Theorem~2.22]{GSbidual}. In particular $\Psi(1)\geq1$.
By Izumi's criterion \cite[Theorem~2.8]{Iz}, finite Watatani
index amounts to finite probabilistic index together with
$\Psi(1)\in Z(M(\mathcal{A}))$, where $M(\mathcal{A})$ is the multiplier algebra.
In that case $\Ind(E)=\Psi(1)$.

Compatibility in this setting requires $F_{\mathcal{C}},F_{\mathcal{D}}$ to have finite
Watatani index and to satisfy $EF_{\mathcal{C}}=EF_{\mathcal{D}}=E$. We use the angle
of \cite[Proposition~5.1 and Definitions~4.4 and~5.3]{GSbidual}.
It is given by \eqref{eq:cos} on the biduals, with the projections
for $G,F_{\mathcal{C}}^{**},F_{\mathcal{D}}^{**}$ and the normalised dual map
$\Psi(1)^{-1}\Psi$. In the unital case this agrees with the angle
of Section~\ref{sec:prelim} by \cite[Proposition~5.2]{GSbidual}.
A finite quasi-basis for $G$ need not exist
\cite[Example~2.15]{Iz}. We compare the two normal dual maps on
a common increasing net.

\begin{theorem}\label{th:nonunital}
Let $\mathcal{B}\subseteq \mathcal{A}$ be $C^*$-algebras, possibly non-unital, and
let $E\colon \mathcal{A}\to \mathcal{B}$ be a conditional expectation of finite
Watatani index in the sense of Izumi.
Let $\mathcal{P}\ne0$ be any $C^*$-algebra and write $\mathcal{L}_{\mathcal{P}}=\mathcal{L}\otimes_{\min}\mathcal{P}$.
Then $E_{\mathcal{P}}=E\otimes\id_{\mathcal{P}}$ has finite Watatani index and
\[
          \Ind(E_{\mathcal{P}})=\Ind(E)\otimes 1_{M(\mathcal{P})} .
\]
If $\mathcal{C},\mathcal{D}$ properly contain $\mathcal{B}$ and are compatible in the sense of
\cite[Section~5]{GSbidual}, then $\mathcal{C}_{\mathcal{P}},\mathcal{D}_{\mathcal{P}}$ are compatible and
\[
        \alpha_{E_{\mathcal{P}}}(\mathcal{C}_{\mathcal{P}},\mathcal{D}_{\mathcal{P}})=\alpha_E(\mathcal{C},\mathcal{D}).
\]
\end{theorem}

\begin{proof}
Write $\widetilde{\mathcal{M}}=(\mathcal{A}_{\mathcal{P}})^{**}$, $\widetilde{\mathcal{N}}=(\mathcal{B}_{\mathcal{P}})^{**}$. Put $\widetilde G=E_{\mathcal{P}}^{**}$.
The Pimsner--Popa inequality passes to $G$ by normality, so $G$
is faithful. If $h$ is the unit of $\mathcal{N}$, then $G(1_{\mathcal{M}})=h$
by bimodularity, and $G(1_{\mathcal{M}}-h)=0$ gives $h=1_{\mathcal{M}}$.
By \cite[Theorem~1]{FK}, the map
$L G-\id_{\mathcal{M}}$ is completely positive for some finite scalar $L\geq 1$. Restrict
to $\mathcal{A}$ and tensor with $\id_{\mathcal{P}}$. This proves that $E_{\mathcal{P}}$ has finite
probabilistic index. The same unit argument now gives
$1_{\widetilde{\mathcal{N}}}=1_{\widetilde{\mathcal{M}}}$.

The multiplier actions induce commuting normal unital
$*$-homomorphisms
\[
  \pi\colon \mathcal{M}\longrightarrow\widetilde{\mathcal{M}},\qquad
  \nu\colon \mathcal{P}^{**}\longrightarrow\widetilde{\mathcal{M}}
\]
extending $a\mapsto a\otimes1$ and $p\mapsto1\otimes p$.
The map $\pi$ is faithful. Indeed, for any state $\omega$ of $\mathcal{P}$,
$(\id_{\mathcal{A}}\otimes\omega)^{**} \circ \pi=\id_{\mathcal{M}}$, first on $\mathcal{A}$ by using
a contractive approximate identity of $\mathcal{P}$ and then by normality.
The products $\pi(a)\nu(p)$, $a\in \mathcal{A}$, $p\in \mathcal{P}$, span an
ultraweakly dense subspace of $\widetilde{\mathcal{M}}$.
Moreover $\pi(\mathcal{N}),\nu(\mathcal{P}^{**})\subseteq\widetilde{\mathcal{N}}$ and
\begin{equation}\label{eq:intertwine}
             \widetilde G\pi(x)=\pi G(x)\qquad(x\in \mathcal{M}).
\end{equation}
For the first containment use a contractive approximate identity
of $\mathcal{P}$ and pass to the ultraweak closure. For the second use the common unit of
$\mathcal{N},\mathcal{M}$ and an approximate identity of $\mathcal{B}$. The identity follows first on
elementary tensors with the second component tending to the unit,
then by normality. No identification of the bidual of the minimal
tensor product with a spatial von Neumann tensor product is used.

Let $e,\widetilde e$ be the Jones projections of $G,\widetilde G$.
Denote the unnormalised normal dual maps on their von Neumann
basic constructions by $\Psi,\widetilde\Psi$. They are bounded for
finite probabilistic index and satisfy
$\Psi(x e y^*)=xy^*$ and the analogous tilded formula
\cite[Theorem~2.22]{GSbidual}. We first compare their values at $1$.

\smallskip
For a nonempty finite subset $F=\{x_1,\ldots,x_l\}\subset \mathcal{M}$ and an
integer $m\ge1$, let
\[
 S_F=\sum_i x_i e x_i^*,\qquad
 b_{F,m}=S_F(S_F+m^{-1}1)^{-1}.
\]
Order the pairs by inclusion of $F$ and increasing $m$. The net
increases to $1$ in the strong operator topology. Indeed
$t/(t+m^{-1})$ is operator monotone and its limit is the support
projection. The supremum of the range projections of $xe$ is $1$,
since the module vectors $x e(1)=x$ exhaust $\mathcal{M}$.
Define $\widetilde b_{F,m}$ by replacing $x_i,e$ with
$\pi(x_i),\widetilde e$. This net also increases to $1$.
To see this let $Q$ be the supremum of the range projections of
$\pi(x)\widetilde e$ for $x\in \mathcal{M}$. It commutes with $\nu(\mathcal{P}^{**})$, which commutes
with both $\pi(\mathcal{M})$ and $\widetilde e$. Hence
\[
 (1-Q)\pi(x)\nu(y)\widetilde e=0\qquad(x\in \mathcal{M},\ y\in \mathcal{P}^{**}).
\]
The left action is normal \cite[Theorem~3.1(1)]{GSbidual},
as is seen by evaluating its module
matrix coefficients $\widetilde G(z^*x z)$ and using the normality
of $\widetilde G$. Ultraweak density now gives
$(1-Q)\widetilde{\mathcal{M}}\widetilde e=0$, so $Q=1$ as before.

If $[h_{ij}]=([G(x_i^*x_j)]_{ij}+m^{-1}I_l)^{-1}\in\M_l(\mathcal{N})$, then
\begin{equation}\label{eq:finite}
 b_{F,m}=\sum_{i,j}x_i h_{ij} e x_j^*,\qquad
 \widetilde b_{F,m}
  =\sum_{i,j}\pi(x_i h_{ij})\widetilde e\,\pi(x_j)^* .
\end{equation}
For the first formula apply
$R R^*(R R^*+\lambda)^{-1}=R(R^*R+\lambda)^{-1}R^*$
to the row $R=(x_i e)_i$. Indeed, $R^*R=[G(x_i^*x_j)e]_{ij}$,
and only the compression of the inverse to the diagonal
amplification of $e$ contributes. The second formula follows from \eqref{eq:intertwine}.
Applying the dual maps yields
\[
 \widetilde\Psi(\widetilde b_{F,m})
 =\pi\Big(\sum_{i,j} x_i h_{ij} x_j^*\Big)=\pi(\Psi(b_{F,m})) .
\]
Normality gives $\widetilde\Psi(1)=\pi(\Psi(1))$.
Since $\Psi(1)=\Ind(E)\in Z(M(\mathcal{A}))$, its image is the central
multiplier $\Ind(E)\otimes1_{M(\mathcal{P})}$ of $\mathcal{A}_{\mathcal{P}}$.
Izumi's criterion \cite[Theorem~2.8]{Iz} proves the first assertion.

\smallskip
Apply the first assertion to $F_{\mathcal{C}}$ and $F_{\mathcal{D}}$ separately. Their
amplifications are compatible because the identities of expectations
hold on elementary tensors. Proper containment persists by slicing.
For $\mathcal{L}=\mathcal{B},\mathcal{C},\mathcal{D}$ take $F_{\mathcal{B}}=E$ and denote by $e_{\mathcal{L}},\widetilde e_{\mathcal{L}}$
the projections for $F_{\mathcal{L}}^{**},(F_{\mathcal{L}}\otimes\id_{\mathcal{P}})^{**}$ on the
respective modules. As in \eqref{eq:intertwine}, the amplified
expectations intertwine $\pi$. On module vectors,
\[
  e_{\mathcal{L}} x e=F_{\mathcal{L}}^{**}(x)e,\qquad
  \widetilde e_{\mathcal{L}}\pi(x)\widetilde e=\pi(F_{\mathcal{L}}^{**}(x))\widetilde e.
\]
For a word $T=e_{\mathcal{L}_1}\cdots e_{\mathcal{L}_k}$ let
$G_T=F_{\mathcal{L}_1}^{**}\circ\cdots\circ F_{\mathcal{L}_k}^{**}$. Iteration gives
$Txe=G_T(x)e$ and
$\widetilde T\pi(x)\widetilde e=\pi(G_T(x))\widetilde e$ for
the corresponding word $\widetilde T$. Hence \eqref{eq:finite} gives
\[
 \widetilde\Psi(\widetilde T\widetilde b_{F,m})
 =\pi\Big(\sum_{i,j}G_T(x_i h_{ij})x_j^*\Big)
 =\pi(\Psi(T b_{F,m})).
\]
Taking ultraweak limits gives $\widetilde\Psi(\widetilde T)=\pi(\Psi(T))$.
Normalising the dual maps by their values at $1$ preserves this
intertwining. By linearity it applies to the products defining
the angle in \cite[Definitions~4.4 and~5.3]{GSbidual}.
As $\pi$ is isometric, the numerator and both denominator factors
are unchanged. This proves the result.
\end{proof}

\section{Angles between matrix masas}\label{sec:matrix}

For the rest of the paper $n\geq2$, $\mathcal{A}=\Mn$, $\mathcal{B}=\C I_n$
and $E(x)=\tau_n(x)I_n$. Write $E_{ij}$ for the standard matrix units and $\xi_i$ for
the coordinate vectors. Let
\[
   \mathcal{C}=u\Delta_nu^*,\qquad \mathcal{D}=v\Delta_nv^*,\qquad
   w=u^*v,\qquad P_i=uE_{ii}u^*,\quad Q_j=vE_{jj}v^* .
\]
Thus $P_i,Q_j$ are the atoms of the two masas and
$\Tr(P_iQ_j)=|w_{ij}|^2$. We use $\norm{\cdot}$ for the operator norm on matrices.
For a vector $x$, $x^*$ denotes its conjugate transpose.

\Needspace{7\baselineskip}
\begin{proposition}\label{prop:angle}
With the above notation,
\begin{equation}\label{eq:matrixangle}
   \cos\alpha(\mathcal{C},\mathcal{D})=\frac{\norm{T_w}}{n-1},\qquad
   T_w=\left[(n|w_{ij}|^2-1)w_{ij}\right]_{i,j=1}^n .
\end{equation}
The angle is zero precisely when $\mathcal{C}$ and $\mathcal{D}$ share a rank-one projection. This is
equivalent to $\max_{i,j}|w_{ij}|=1$. The angle is $\pi/2$ if and only if $w$ is a
Hadamard unitary, that is, $|w_{ij}|=1/\sqrt n$ for all $i,j$.
\end{proposition}
\begin{proof}
For $x=\sum_i\lambda_iP_i\in \mathcal{C}$ we have $E(P_ix)=\lambda_i I_n/n$, so
\[
   \sum_i\sqrt n P_i E(\sqrt n P_ix)=\sum_i\lambda_iP_i=x.
\]
Taking adjoints gives the other quasi-basis identity. Thus $\{\sqrt n P_i\}_i$ is a
quasi-basis for $E|_{\mathcal{C}}$, and similarly $\{\sqrt n Q_j\}_j$ is one for $E|_{\mathcal{D}}$. In
particular,
\[
                K_{\mathcal{C}}=n\sum_i P_i=nI_n,\qquad K_{\mathcal{D}}=n\sum_j Q_j=nI_n .
\]
For $E$ itself, the quasi-basis $\{\sqrt n E_{ij}\}_{i,j}$ gives $\Ind(E)=n^2I_n$.
Hence $a=b=(n-1)/n^2$ in \eqref{eq:cos}. Using $pq=e_{\mathcal{C}}e_{\mathcal{D}}-e_{\mathcal{B}}$ and
$\tau_n(P_iQ_j)=|w_{ij}|^2/n$ in \eqref{eq:dual} and \eqref{eq:inter}, we get
\[
   n^2z=n\sum_{i,j}|w_{ij}|^2P_iQ_j-I_n,\qquad n^2u^*zv=T_w,
\]
where the second identity follows from $u^*P_iQ_jv=w_{ij}E_{ij}$. This proves
\eqref{eq:matrixangle}.

Since $\mathcal{C}$ and $\mathcal{D}$ are finite dimensional and abelian, and both restricted indices are
scalar, Theorem~\ref{thm:summand} gives
\[
   \alpha(\mathcal{C},\mathcal{D})=0
   \quad\Longleftrightarrow\quad
   s\mathcal{C}=s\mathcal{D}\ \text{for some nonzero projection }s\in \mathcal{C}\cap \mathcal{D} .
\]
Write such an $s$ as $\sum_{i\in J}P_i$ with $J\ne\varnothing$. For each $i\in J$,
\[
                     P_i=sP_i\in s\mathcal{C}=s\mathcal{D}\subseteq \mathcal{D} .
\]
Thus every atom of $\mathcal{C}$ below $s$ is a common rank-one projection. Conversely, if $P$
is a rank-one projection in $\mathcal{C}\cap \mathcal{D}$, then
\[
              \C P\subseteq P\mathcal{C}=P\mathcal{C}P\subseteq P\Mn P=\C P .
\]
Similarly $P\mathcal{D}=\C P$, so $s=P$ satisfies the criterion. Finally, $P_i=Q_j$ exactly
when $\Tr(P_iQ_j)=|w_{ij}|^2=1$.

At the other endpoint, $T_w=0$ precisely when every nonzero entry of $w$ has modulus
$1/\sqrt n$. Since every row has norm one, all entries must then be nonzero.
\end{proof}

\begin{corollary}[The largest common summand]\label{cor:common-atoms}
Let $\mathcal{P}_1(\mathcal{C}\cap \mathcal{D})$ denote the set of rank-one projections belonging to both
masas. With the convention that an empty sum is zero, the projection in \eqref{eq:r}
is
\begin{equation}\label{eq:common-atoms}
          r=\mathbf 1_{\{ab\}}(z^*z)
            =\sum_{P\in\mathcal{P}_1(\mathcal{C}\cap \mathcal{D})}P .
\end{equation}
In particular, the multiplicity of $n-1$ as a singular value of $T_w$ equals the
number of common rank-one projections.
\end{corollary}
\begin{proof}
Distinct common atoms are orthogonal, so their sum $s_0$ is a projection in $\mathcal{C}\cap
\mathcal{D}$. Since $P\mathcal{C}=P\mathcal{D}=\C P$ for every common atom $P$, we have
\[
           s_0\mathcal{C}=\bigoplus_{P\in\mathcal{P}_1(\mathcal{C}\cap \mathcal{D})}\C P=s_0\mathcal{D} .
\]
Conversely, the proof of Proposition~\ref{prop:angle} shows that every projection
$s\in \mathcal{C}\cap \mathcal{D}$ with $s\mathcal{C}=s\mathcal{D}$ is a sum of common atoms. Thus $s\leq s_0$. If $s_0\ne0$,
the maximality assertion of Theorem~\ref{thm:summand} gives $r=s_0$. If $s_0=0$, the
angle is positive, so $\norm{z^*z}<ab$ by \eqref{eq:cos} and $r=0$.

Finally, $T_w^*T_w=n^4v^*z^*zv$ and $n^4ab=(n-1)^2$. Hence the spectral projection of
$T_w^*T_w$ at $(n-1)^2$ is $v^*rv$, whose rank is the number of summands in
\eqref{eq:common-atoms}.
\end{proof}

For the pair $\mathcal{C}_1,\mathcal{D}_1$ in Example~\ref{ex:weights},
$\mathcal{C}_1\cap \mathcal{D}_1=\C(E_{11}+E_{22})\oplus\C E_{33}$.
The projection $E_{11}+E_{22}$ is minimal in the intersection, but it splits into
different pairs of atoms in the two masas. Only $E_{33}$ is a common atom, so
\eqref{eq:common-atoms} gives $r=E_{33}$.

Since $F_{\mathcal C}(Q_j)=\sum_i|w_{ij}|^2P_i$, the relative unitary
$w$ is Hadamard exactly when $F_{\mathcal C}F_{\mathcal D}=E$.
This is orthogonality in the sense of Popa \cite{Popa}.
A single entry of modulus one suffices for zero angle, whereas
an angle of $\pi/2$ specifies the modulus of every entry.

\begin{proposition}\label{prop:overlap}
Set $m=\max_{i,j}|w_{ij}|$ and $\rho=(nm^2-1)/(n-1)$. Then
\begin{equation}\label{eq:bounds}
              m\rho\leq\cos\alpha(\mathcal{C},\mathcal{D})
              \leq\left(\frac{n\max_j\sum_i|w_{ij}|^4-1}{n-1}\right)^{1/2}
              \leq\sqrt{\rho}.
\end{equation}
In particular,
\[
                \min_{i,j}\norm{P_i-Q_j}
                    \leq\sqrt{\frac{n-1}{n}}\,\sin\alpha(\mathcal{C},\mathcal{D}).
\]
\end{proposition}
\begin{proof}
The lower bound follows by taking an entry of modulus $m$ in \eqref{eq:matrixangle}.
For the upper bound, set $A_k=E_{kk}-I_n/n$ and
$B_k=\diag(|w_{k1}|^2,\ldots,|w_{kn}|^2)-I_n/n$. Since $\sum_k B_k=0$,
\[
      T=\frac{1}{n}T_w=\left[(|w_{ij}|^2-1/n)w_{ij}\right]_{ij}
          =\sum_k A_kwB_k .
\]
Factoring this sum as the product of the block row $(A_kw)_k$ and the block column
with entries $B_k$ yields
\[
 \norm T^2\leq\left\|\sum_k A_k^2\right\|
                   \left\|\sum_k B_k^2\right\|
       =\left(1-\frac1n\right)
             \max_j\left(\sum_k|w_{kj}|^4-\frac1n\right).
\]
Now use $\cos\alpha=n\norm T/(n-1)$ and $\sum_k|w_{kj}|^4\leq m^2$. Finally,
restricting $P_i-Q_j$ to the span of the two ranges gives
$\norm{P_i-Q_j}^2=1-|w_{ij}|^2$. The last estimate follows from
$\cos^2\alpha\leq\rho$.
\end{proof}

\begin{remark}\label{rem:flat}
Suppose that within each column $j$ all nonzero entries of $w$ have the same modulus.
Let $k_j$ be their number. The matrix in \eqref{eq:matrixangle} is then
$w\diag(n/k_j-1)_{j=1}^n$. Thus
\[
              \cos\alpha(\mathcal{C},\mathcal{D})=\frac{n-k_*}{(n-1)k_*},
                    \qquad k_*=\min_j k_j .
\]
This includes direct sums of Hadamard unitaries of possibly different sizes.
\end{remark}

\section{Comparison with the Kadison--Kastler distance}\label{sec:compare}

By unitary invariance of $\dkk$ and \eqref{eq:matrixangle}, we may
take $\mathcal C=\Delta_n$ and $\mathcal D=w\Delta_nw^*$.

\begin{lemma}\label{lem:column}
Let $d=\dkk(\Delta_n,w\Delta_nw^*)$. If $t$ is the largest squared
modulus in any given row or column of $w$, then
\begin{equation}\label{eq:column}
                  d^2\geq 1-\big(\max\{2t-1,0\}\big)^2 .
\end{equation}
If $d<1$, each row and column has exactly one entry of squared
modulus at least $(1+\sqrt{1-d^2})/2$.
\end{lemma}
\begin{proof}
Fix a column $j$ and put $\xi=w\xi_j$. For a diagonal unitary
$x=\diag(\lambda_1,\ldots,\lambda_n)$ and any $y\in w\Delta_nw^*$, the vector $y\xi$
is a scalar multiple of $\xi$. Projection onto $\xi^\perp$ gives
\begin{equation}\label{eq:test}
       \norm{x-y}^2\geq \norm{(I_n-\xi\xi^*)x\xi}^2
             =1-\left|\sum_i |w_{ij}|^2\lambda_i\right|^2 .
\end{equation}

For nonnegative weights summing to one and having largest value $t$, the minimum
modulus of their sum with arbitrary unimodular phases is $\max\{2t-1,0\}$. If
$t\geq1/2$, the triangle inequality gives the lower bound and one takes the largest
term opposite to all others. If $t<1/2$, set aside a term of weight $t$. The
remaining terms give length $1-t$ when aligned. They can also give length at most $t$
by adding each term in the direction opposite to the current sum, since each
successive length is the absolute difference of two numbers in $[0,t]$. By continuity
and connectedness of the torus of phases, they attain length $t$. The term set aside
cancels this sum.

Choose these phases for the weights $|w_{ij}|^2$. Since the
right-hand side of \eqref{eq:test} is independent of $y$ and $x$ is
a contraction, taking the infimum over $y\in(w\Delta_nw^*)_1$
proves \eqref{eq:column}. Apply the column argument to $w^*$ for the assertion about
rows. If $d<1$, each row and column must therefore contain an entry of squared
modulus at least $(1+\sqrt{1-d^2})/2>1/2$. There can be only one such entry in each.
\end{proof}

\begin{corollary}\label{cor:tensor}
For any two distinct masas $\mathcal{C},\mathcal{D}$ of $\M_n(\C)$,
$\dkk(\mathcal{C}^{\otimes m},\mathcal{D}^{\otimes m})=1$ for all sufficiently large $m$.
The angles of these powers are identically zero if the masas
share a rank-one projection, and otherwise converge to $\pi/2$.
\end{corollary}
\begin{proof}
The relative unitary $w$ is not monomial, since monomial unitaries normalise $\Delta_n$.
Thus some column has largest
squared modulus $t<1$. The corresponding repeated column of
$w^{\otimes m}$ has largest squared modulus $t^m$. Lemma~\ref{lem:column} gives
distance one as soon as $t^m\le 1/2$. Use
Proposition~\ref{prop:angle} and Proposition~\ref{prop:tensor} for
the angles.
\end{proof}

\Needspace{8\baselineskip}
\begin{theorem}\label{thm:compare}
Let $\mathcal{C}=u\Delta_nu^*$ and $\mathcal{D}=v\Delta_nv^*$, with $w=u^*v$. Then
\begin{equation}\label{eq:comparison}
                         \sin\alpha(\mathcal{C},\mathcal{D})\leq\dkk(\mathcal{C},\mathcal{D}).
\end{equation}
For $n=2$ one has
\begin{equation}\label{eq:two}
                 \sin\alpha(\mathcal{C},\mathcal{D})=\dkk(\mathcal{C},\mathcal{D})=2|w_{11}w_{12}|.
\end{equation}
For $n\geq3$ equality in \eqref{eq:comparison} holds if and only if $\mathcal{C}=\mathcal{D}$ or $w$ is a
Hadamard unitary.
\end{theorem}
\begin{proof}
Write $d=\dkk(\mathcal{C},\mathcal{D})$ and $m=\max_{i,j}|w_{ij}|$. Suppose first that $n\geq3$. By
Proposition~\ref{prop:overlap} and Lemma~\ref{lem:column} it suffices to check the
middle inequality in
\begin{equation}\label{eq:chain}
   \cos\alpha(\mathcal{C},\mathcal{D})\geq m\frac{nm^2-1}{n-1}
             \geq\max\{2m^2-1,0\}\geq\sqrt{1-d^2}.
\end{equation}
If $m<1/\sqrt2$, the middle inequality follows from $nm^2\geq1$,
with equality only for $m=1/\sqrt n$. For $m\geq1/\sqrt2$, we have
\[
 m\frac{nm^2-1}{n-1}-(2m^2-1)
   =\frac{m(n-3)(1-m^2)}{2(n-1)}
     +\frac{(1-m)^2(3m+2)}{2}.
\]
Both terms are nonnegative, and the second is positive for $m<1$.
This proves \eqref{eq:chain} and hence \eqref{eq:comparison}.

If equality holds in \eqref{eq:comparison}, then
$\cos\alpha(\mathcal{C},\mathcal{D})=\sqrt{1-d^2}$. Hence equality holds throughout
\eqref{eq:chain}, so $m=1/\sqrt n$ or $m=1$. In the first case each
column has norm one and all entries have modulus at most $1/\sqrt n$.
Thus $w$ is a Hadamard unitary. In the second case
Proposition~\ref{prop:angle} gives $\alpha(\mathcal{C},\mathcal{D})=0$, so equality in
\eqref{eq:comparison} forces $d=0$ and hence $\mathcal{C}=\mathcal{D}$. Conversely, if
$\mathcal{C}=\mathcal{D}$ both sides vanish. If $w$ is a Hadamard unitary, the angle is
$\pi/2$ and \eqref{eq:comparison} gives $d=1$.

Now let $n=2$ and put $t=|w_{11}|^2$. The squared moduli in the
first row are $t,1-t$ and those in the second are $1-t,t$.
Thus $T_w=(2t-1)JwJ$, where $J=\diag(1,-1)$. Since $JwJ$ is unitary,
\[
 \cos\alpha(\mathcal{C},\mathcal{D})=|2t-1|=\sqrt{1-(2|w_{11}w_{12}|)^2}.
\]
Applying Lemma~\ref{lem:column} with $\max\{t,1-t\}$ gives
$d\geq 2\sqrt{t(1-t)}$. For the reverse inequality, let
$x=\diag(x_1,x_2)\in(\Delta_2)_1$ and let $z$ be the diagonal part
of $w^*xw$. Then $\norm z\leq1$. By orthogonality of the columns of
$w$, the off-diagonal entries of $w^*xw$ are
$(x_1-x_2)\overline{w_{11}}w_{12}$ and
$(x_1-x_2)\overline{w_{12}}w_{11}$. Hence
\[
  \norm{x-wzw^*}=\norm{w^*xw-z}
      =|x_1-x_2|\sqrt{t(1-t)}\leq2\sqrt{t(1-t)}.
\]
Replacing $w$ by $w^*$ gives the other directed estimate, proving
\eqref{eq:two}.
\end{proof}

\smallskip
\noindent\emph{The two-dimensional formula.}
In the formula of Gupta and Sharma \cite[Theorem~4.4, pp.~59--60]{GS},
the exponent of $2|\lambda_{11}||\lambda_{12}|$ under the square root
should be $2$ in place of $4$. To see where the two expressions
diverge, put $a=|\lambda_{11}|^2$ and $b=|\lambda_{12}|^2$, so
$a+b=1$. In the calculation of $T^*T$ across pp.~59--60 of \cite{GS},
the first term in the eigenvalue is
$\big(2(a^2+b^2)-(a+b)^2\big)^2/16=(a-b)^4/16$.
Thus, in their notation,
\[
 T^*T=\left(\frac{(a-b)^4}{16}+\frac{ab(a-b)^2}{4}\right)I_2
     =\frac{(a-b)^2}{16}I_2 .
\]
It follows that $\cos\alpha=4\norm T=|a-b|
=\sqrt{1-(2|\lambda_{11}||\lambda_{12}|)^2}$, in agreement with
the computation above. The endpoint characterisations and the range
of the angle in \cite[Corollaries~4.5 and~4.6]{GS} remain unchanged.

\subsection*{The two extreme level sets}
Small unitary perturbations can give arbitrarily small positive
Kadison--Kastler distances, as in
\cite[Example~6.18]{GK}. Here we ask which distances can occur while
the angle stays zero, and which angles can occur while the distance
stays one. We keep the dimension fixed.

\Needspace{8\baselineskip}
\begin{theorem}\label{thm:ranges}
For every $n\geq3$ the following statements hold for masas in $\Mn$.
\begin{enumerate}
\item[\rm (i)] At angle zero the set of distances is $[0,1]$.
\item[\rm (ii)] At distance one, among pairs with scalar intersection, the set of
angles is $(0,\pi/2]$.
\item[\rm (iii)] For every $0<d<1$ the infimum of the angles among pairs with scalar
intersection and distance $d$ is zero. This infimum is not attained.
\end{enumerate}
\end{theorem}
\begin{proof}
Fix $\mathcal{C}=\Delta_n$ and write $\mathcal{D}(w)=w\Delta_nw^*$. Both invariants are continuous in
$w$. For the angle use \eqref{eq:matrixangle}, and for the distance use
\begin{equation}\label{eq:cont}
                    \dkk(\mathcal{D}(w),\mathcal{D}(v))\leq2\norm{w-v},
\end{equation}
obtained by comparing $wxw^*$ with $vxv^*$ for the same diagonal contraction $x$.

For (i), take $w_\theta=R_\theta\oplus I_{n-2}$, with $0\leq\theta\leq\pi/4$. A
common atom gives zero angle. The two unit balls are products of the respective
two-dimensional unit balls with the same diagonal unit ball on the complementary
block. The norm of a block diagonal operator is the maximum of the block norms.
Consequently \eqref{eq:two} gives
\[
                         \dkk(\mathcal{C},\mathcal{D}(w_\theta))=\sin(2\theta).
\]

For (ii), observe that if one column of $w$ has no zero entry, then $\mathcal{C}\cap \mathcal{D}(w)=\C
I_n$. Indeed, a diagonal operator in the intersection has that column as an
eigenvector and must be scalar. We shall vary the first column while keeping its
largest squared modulus at most $1/2$. Lemma~\ref{lem:column} then keeps the distance
equal to one.

Set $\eta=(\xi_1+\xi_2)/\sqrt2$ and $\zeta=(\xi_3+\cdots+\xi_n)/\sqrt{n-2}$. Starting
at $w_{\pi/4}$, multiply on the left by the rotation in the ordered plane
$(\eta,\zeta)$ which sends $\eta$ to
\[
              \cos\varphi\,\eta+\sin\varphi\,\zeta,\qquad
              0\leq\varphi\leq\arccos\sqrt{2/n},
\]
and fixes the orthogonal complement. This is the first column of the new unitary. Its
squared moduli are $\cos^2\varphi/2$ in the first two places and
$\sin^2\varphi/(n-2)\leq1/n$ elsewhere. For $\varphi>0$ every entry of this column is
nonzero. At the endpoint it is the constant unit vector with entries $1/\sqrt n$.

Join the endpoint to the Fourier unitary
\[
          \mathcal{F}_n=\left[n^{-1/2}
                 \exp\big(2\pi\mathrm i(j-1)(k-1)/n\big)\right]_{j,k=1}^n
\]
while fixing the first column. Such a path exists since the unitary group on the
orthogonal complement of that column is path connected. The resulting path starts at
angle zero and ends at angle $\pi/2$. Except at its initial point, the intersection
is scalar, so the angle is positive by Proposition~\ref{prop:angle}. Continuity
proves (ii).

For (iii), let $V_\varepsilon$ rotate the ordered plane $(\xi_2,\zeta)$ through a
small positive angle $\varepsilon$, fixing its orthogonal complement. The first
column of $V_\varepsilon w_\theta$ is
\[
  \cos\theta\,\xi_1+\sin\theta
                     (\cos\varepsilon\,\xi_2+\sin\varepsilon\,\zeta).
\]
At $\theta=0$ the distance tends to zero as $\varepsilon\to0$ by \eqref{eq:cont}. At
$\theta=\pi/4$ it is one by Lemma~\ref{lem:column}. For all sufficiently small
$\varepsilon>0$ choose $\theta_\varepsilon\in(0,\pi/4)$ giving the prescribed
distance. The first column has no zero entry. The angles tend to zero by uniform
continuity on the unitary group, since $\norm{V_\varepsilon
w_\theta-w_\theta}=\norm{V_\varepsilon-I_n}$ and the angle vanishes along the entire
original path. A common atom is impossible under scalar intersection.
\end{proof}

\section{Distance, relative entropy and the Pimsner--Popa constant}\label{sec:entropy}

Let $F_{\mathcal{D}}$ be the trace-preserving expectation onto $\mathcal{D}$. We use
natural logarithms and put $\eta(t)=-t\log t$ for $t>0$, with
$\eta(0)=0$. We use Choda's modified relative entropy \cite{Choda}
and the Pimsner--Popa constant, with the order of the arguments
as in Bakshi and Guin \cite[Definitions~2.12 and~2.17, pp.~10--12]{BGu}.
For the ordered pair $(\mathcal{C},\mathcal{D})$ these are given by
\begin{align*}
 h(\mathcal{C}\mid \mathcal{D})&=\sup_{\{x_\ell\}}\sum_\ell
       \big(\tau_n(\eta(F_{\mathcal{D}}(x_\ell)))-\tau_n(\eta(x_\ell))\big),\\
 \lambda(\mathcal{C},\mathcal{D})&=\sup\{t\geq0:F_{\mathcal{D}}(x)\geq tx\text{ for every }x\in \mathcal{C}_+\}.
\end{align*}
The first supremum runs over finite families in $\mathcal{C}_+$ with sum $I_n$. No inclusion
between $\mathcal{C}$ and $\mathcal{D}$ is assumed. We use the modified entropy $h$ throughout.

For $w=u^*v$ put $p_{ij}=|w_{ij}|^2$ and
$k_i=\#\{j:p_{ij}>0\}$. By  \cite{Choda} and \cite[Theorem~4.2, p.~19]{BGu}, respectively,
\begin{equation}\label{eq:invariants}
       h(\mathcal{C}\mid \mathcal{D})=\frac1n\sum_{i,j}\eta(p_{ij}),\qquad
       \lambda(\mathcal{C},\mathcal{D})^{-1}=\max_i k_i.
\end{equation}
Here $k_i$ is the Hamming number of column $i$ of $w^*$
\cite[Definition~4.1]{BGu}.

For completeness, write $x_\ell=\sum_i a_{\ell i}P_i$ in the entropy formula. Then
$\sum_\ell a_{\ell i}=1$ and $F_{\mathcal{D}}(x_\ell)=\sum_j(\sum_i a_{\ell i}p_{ij})Q_j$. By
subadditivity of $\eta$ on nonnegative scalars and the identity
$\eta(ab)=a\eta(b)+b\eta(a)$,
\[
 \sum_{\ell,j}\eta\Big(\sum_i a_{\ell i}p_{ij}\Big)
  \leq \sum_{\ell,i,j}\eta(a_{\ell i}p_{ij})
  =\sum_{i,j}\eta(p_{ij})+\sum_{\ell,i}\eta(a_{\ell i}).
\]
Equality holds for the family of atoms $\{P_i\}$, which proves the first formula.

For the second identity, take $\mathcal{C}=\Delta_n$ and $\mathcal{D}=w\Delta_nw^*$ by
unitary conjugacy. Test $F_{\mathcal{D}}(x)\geq tx$ on the atoms $E_{ii}$
\cite[Lemma~4.4]{BGu}. Conjugation by $w^*$ gives
\[
   \diag(p_{i1},\ldots,p_{in})\geq t\,\xi\xi^*,\qquad \xi=w^*\xi_i .
\]
On its support the inverse square root of the diagonal matrix sends
$\xi$ to a vector with $k_i$ unimodular coordinates. Thus the
inequality holds exactly when $t k_i\leq1$.

By strict concavity, $h(\mathcal{C}\mid \mathcal{D})=\log n$ exactly when $w$ is a Hadamard unitary. Thus
maximal entropy, orthogonality and angle $\pi/2$ are equivalent and imply distance
one. In dimension two the converse follows from \eqref{eq:two}. In that dimension
every pair of distinct masas has $\lambda(\mathcal{C},\mathcal{D})=1/2$, since a zero entry in a
two-dimensional unitary forces it to normalise $\Delta_2$.

\subsection*{An entropy bound below distance one}
Bakshi and Guin \cite[Proposition~2.18, p.~13]{BGu} proved
$h(\mathcal{C}\mid \mathcal{D})\leq-\log\lambda(\mathcal{C},\mathcal{D})$. For matrix masas the bound is
$\log k$, where $k=\max_i k_i$. Lemma~\ref{lem:column} gives a strict
improvement when $0<\dkk(\mathcal{C},\mathcal{D})<1$. Write $H_2(t)=\eta(t)+\eta(1-t)$.

\Needspace{9\baselineskip}
\begin{theorem}\label{thm:entropy}
Suppose $0<d=\dkk(\mathcal{C},\mathcal{D})<1$. Set $k=\lambda(\mathcal{C},\mathcal{D})^{-1}$ and $s=(1+\sqrt{1-d^2})/2$. Then $k\geq2$ and
\begin{equation}\label{eq:entropybound}
                 h(\mathcal{C}\mid \mathcal{D})\leq H_2(s)+(1-s)\log(k-1).
\end{equation}
Equality holds precisely when every row of $(p_{ij})$ contains one entry equal to
$s$, exactly $k-1$ entries equal to $(1-s)/(k-1)$ and zeros elsewhere. For every
prescribed $d\in(0,1)$ and every power of two $k\geq2$ dividing $n$, equality is
attained with $\lambda(\mathcal{C},\mathcal{D})=1/k$.
\end{theorem}
\begin{proof}
If $k=1$, the relative unitary is a product of a diagonal unitary and a permutation
matrix, contradicting $d>0$. By Lemma~\ref{lem:column}, the largest entry $t_i$ in
row $i$ of $(p_{ij})$ satisfies $t_i\geq s>1/2$. Distribute the remaining mass
$1-t_i$ among at most $k-1$ places. Concavity gives
\[
        \sum_j\eta(p_{ij})\leq H_2(t_i)+(1-t_i)\log(k-1).
\]
The derivative of the right-hand side as a function of $t_i$ on $(1/2,1)$ is
$\log((1-t_i)/(t_i(k-1)))<0$. Hence the maximum occurs at $t_i=s$. Since $s<1$,
strict concavity then forces all $k-1$ remaining places to have equal positive mass.
Averaging over $i$ proves the inequality and its equality criterion.
Since $s>1/2\geq1/k$, the probability vector with one entry $s$ and
$k-1$ entries $(1-s)/(k-1)$ is nonuniform. Its entropy, the
right-hand side of \eqref{eq:entropybound}, is therefore strictly
less than $\log k$.

We construct extremisers. For every power of two $k\geq2$ there is a real
skew-symmetric matrix $S_k$ with zero diagonal, off-diagonal entries in $\{1,-1\}$
and $S_k^2=-(k-1)I_k$. Indeed, the doubling construction for skew-Hadamard matrices
(see \cite{KoK}) gives the recursion
\[
 S_2=\begin{pmatrix}0&1\\-1&0\end{pmatrix},\qquad
 S_{2r}=\begin{pmatrix} S_r&S_r+I_r\\ S_r-I_r&-S_r\end{pmatrix}.
\]
Multiplication shows that $S_{2r}^2$ has diagonal blocks $2S_r^2-I_r$ and zero
off-diagonal blocks. Put $Q=S_k/\sqrt{k-1}$, so $Q^*=-Q$ and $Q^*Q=I_k$. The unitary
\[
                   V=\sqrt{s}\,I_k+\sqrt{1-s}\,Q
\]
has the prescribed squared moduli. Let $w$ be the direct sum of $n/k$ copies of $V$.
Write $Q_0$ for the corresponding direct sum of copies of $Q$.

It remains to verify that the distance is exactly the prescribed $d$.
Lemma~\ref{lem:column} gives the lower bound $2\sqrt{s(1-s)}=d$. For the reverse
bound put $c=2s-1$. For a diagonal unitary $x$ and $y=wxw^*$ we have
\[
       \norm{x-y}=\norm{xw-wx}
          =\sqrt{1-s}\,\norm{xQ_0-Q_0x}\leq2\sqrt{1-s}.
\]
For any unitaries $x,y$ and $0\leq c\leq1$,
\begin{equation}\label{eq:scale}
       (x-cy)^*(x-cy)=(1-c)^2I_n+c(x-y)^*(x-y).
\end{equation}
It follows that $\norm{x-cy}^2\leq(1-c)^2+4c(1-s)=d^2$. Here $cy$ lies in the unit
ball of $w\Delta_nw^*$. Every diagonal contraction is a convex combination of
diagonal unitaries, so the estimate holds for the entire ball by linearity. The same
proof with $w^*$ gives the reverse directed estimate. Formula \eqref{eq:invariants}
completes the proof.
\end{proof}

There is no finite dimension-independent upper bound for the
entropy in terms of the distance alone. Indeed, fix $s\in(1/2,1)$ in the construction above and let $n=k$ tend to
infinity through powers of two. Then $d=2\sqrt{s(1-s)}$ is fixed and $h(\mathcal{C}\mid \mathcal{D})$
tends to infinity. We can even take $s_n=1-1/\sqrt{\log n}$ for sufficiently large
$n$. The distance $2\sqrt{s_n(1-s_n)}$ tends to zero, whereas $(1-s_n)\log(n-1)$
tends to infinity. Since every entry of the relative unitary is nonzero, the
intersection is scalar.

\subsection*{Maximal distance and small entropy}
The converse to the matching condition in Lemma~\ref{lem:column}
fails. Even when each row and column has an entry of squared
modulus greater than $1/2$, the distance can be one. The following
rank-one perturbation also gives pairs at distance one for which
the entropy tends to zero.

\Needspace{14\baselineskip}
\begin{theorem}\label{thm:path}
Let $n\geq3$, $\xi=n^{-1/2}(1,\ldots,1)^{\mathsf T}$ and $P=\xi\xi^*$. For $0<t\leq\pi$ put
\[
           w_t=I_n+(e^{\mathrm i t}-1)P,\qquad \mathcal{D}_t=w_t\Delta_n w_t^* .
\]
Then $\Delta_n\cap \mathcal{D}_t=\C I_n$, $\lambda(\Delta_n,\mathcal{D}_t)=1/n$, and
\begin{align}
 \dkk(\Delta_n,\mathcal{D}_t)
   &=\begin{cases}
        \sin t &\text{if }0<t\leq \pi/2,\\
        1 &\text{if }\pi/2<t\leq\pi,
      \end{cases} \label{eq:pathdistance}\\
 \cos\alpha(\Delta_n,\mathcal{D}_t)&=\left|1-\frac{2(1-\cos t)}{n}\right| .
                                                        \label{eq:pathangle}
\end{align}
With $b_t=2(1-\cos t)/n^2$, the modified entropy is
\begin{equation}\label{eq:pathentropy}
          h(\Delta_n\mid \mathcal{D}_t)=\eta(1-(n-1)b_t)+(n-1)\eta(b_t).
\end{equation}
\end{theorem}
\begin{proof}
The off-diagonal entries of $w_t$ are $(e^{\mathrm i t}-1)/n$ and its diagonal
entries are $a_t=(n-1+e^{\mathrm i t})/n$. None vanishes since $n\geq3$ and
$0<t\leq\pi$. This gives scalar intersection as in Theorem~\ref{thm:ranges}. The
squared moduli are $b_t$ off the diagonal and $1-(n-1)b_t$ on it, proving the
assertions about $\lambda$ and $h$ by \eqref{eq:invariants}.

For the angle, the matrix in \eqref{eq:matrixangle} is
\[
                          (1-nb_t)(na_tI_n-w_t).
\]
On $\C\xi$ and $\xi^\perp$, respectively, the second factor is multiplication by
$n-1$ and $n-2+e^{\mathrm i t}$. It has norm $n-1$, which yields
\eqref{eq:pathangle}.

To obtain the lower bound for the distance, take $\omega=e^{2\pi\mathrm i/n}$,
$x=\diag(1,\omega,\ldots,\omega^{n-1})$ and $f_j=x^j\xi$ for $0\leq j<n$, using
indices modulo $n$. These vectors form an orthonormal basis. The operator $w_t^*xw_t$
sends $f_j$ to $\gamma_j f_{j+1}$, where
\[
             \gamma_0=e^{\mathrm i t},\quad
             \gamma_{n-1}=e^{-\mathrm i t},\quad
             \gamma_j=1\quad(1\leq j\leq n-2).
\]
For every diagonal $y$, the coefficient $f_{j+1}^*yf_j=\xi^*x^*y\xi$ is independent of $j$. Thus
\begin{align*}
 \inf_{y\in(\Delta_n)_1}\norm{w_t^*xw_t-y}
     &\geq\inf_{\mu\in\C}
       \max\{|1-\mu|,|e^{\mathrm i t}-\mu|,|e^{-\mathrm i t}-\mu|\}.
\end{align*}
For $0<t\leq\pi/2$ the two conjugate points alone give a lower bound of $\sin t$,
attained on the right at $\mu=\cos t$. For $\pi/2\leq t\leq\pi$ the origin belongs to
the convex hull of the three points, since the midpoint of the conjugate points is
$\cos t\leq0$. If $\sum_\ell a_\ell z_\ell=0$ is such a convex combination, then
$\sum_\ell a_\ell|z_\ell-\mu|^2=1+|\mu|^2$. The infimum is therefore one.

For the upper bound it remains to treat $0<t<\pi/2$. Given a diagonal unitary $x$,
put $y=w_txw_t^*$. Since $-I_n\leq P-x^*Px\leq I_n$,
\[
        \norm{x-y}=|e^{\mathrm i t}-1|\,\norm{P-x^*Px}
                                      \leq |e^{\mathrm i t}-1| .
\]
Taking $c=\cos t$ in \eqref{eq:scale} gives
\[
                 \norm{x-cy}^2\leq (1-c)^2+2c(1-c)=\sin^2 t.
\]
Pass to diagonal contractions by convexity and use $w_t^*$ for the reverse direction,
as in Theorem~\ref{thm:entropy}.
\end{proof}

At $t=\pi/2$ the diagonal entries of $w_t$ have squared modulus
$1-2(n-1)/n^2>1/2$. The distance is one for every $n\geq3$, while
\[
     \cos\alpha(\Delta_n,\mathcal{D}_{\pi/2})=1-\frac2n,\qquad
     h(\Delta_n\mid \mathcal{D}_{\pi/2})=O\left(\frac{\log n}{n}\right).
\]
In this example every atom of $\Delta_n$ is close to a distinct atom of $\mathcal{D}_{\pi/2}$.
Indeed, the corresponding rank-one projections are at distance $\sqrt{2(n-1)}/n$. The
Fourier basis in the proof detects the obstruction to approximating a single diagonal
unitary, even as all these individual distances tend to zero.

%% file: aknowledgement.tex
We thank Prof.~Keshab Chandra Bakshi for his helpful comments and for
patiently clarifying several points that arose during the course of
this work. Sumit Kumar is also grateful to Prof.~Bakshi for providing
him with the opportunity to work under his guidance at IIT Kanpur
through Project No.~SPO/ANRF/MATH/2025271.